\documentclass[11pt]{article}
\usepackage{graphicx}
\usepackage{amsmath,amssymb,amsthm,bm}
\usepackage{booktabs}
\usepackage{array}
\usepackage{multirow}
\usepackage{authblk}
\usepackage{xcolor,soul}
\usepackage[round]{natbib}
\usepackage[dvipsnames]{xcolor}
\usepackage{enumerate}
\usepackage{tcolorbox}
\usepackage{ulem}
\usepackage{cancel}
\usepackage{hyperref}
\hypersetup{hidelinks}
\usepackage{geometry}
\usepackage{setspace}
\numberwithin{equation}{section}

\theoremstyle{plain}
\newtheorem{theorem}{Theorem}[section]
\newtheorem{lemma}{Lemma}[section]
\newtheorem{proposition}{Proposition}[section]
\newtheorem{corollary}{Corollary}[section]

\theoremstyle{definition}

\newtheorem{definition}{Definition}[section]

\newtheorem{remark}{Remark}[section]
\newtheorem{condition}{Condition}

\newcommand{\bth}{\bm{\theta}}
\newcommand{\bX}{\bm{X}}
\newcommand{\bY}{\bm{Y}}
\newcommand{\bM}{\bm{M}}

\newcommand{\bI}{\bm{I}}

\newcommand{\bs}{\bm{s}}
\newcommand{\bz}{\bm{z}}
\newcommand{\bx}{\bm{x}}
\newcommand{\by}{\bm{y}}
\newcommand{\bu}{\bm{u}}

\newcommand{\bGamma}{\bm{\Gamma}}
\newcommand{\bLambda}{\bm{\Lambda}}
\newcommand{\bnu}{\bm{\nu}}

\newcommand{\bsigma}{\bm{\Sigma}}

\DeclareMathOperator*{\argmax}{arg\,max}
\DeclareMathOperator*{\argmin}{arg\,min}

\DeclareMathOperator{\pr}{\mathbb{P}}
\DeclareMathOperator{\ep}{\mathbb{E}}
\DeclareMathOperator{\cov}{\mathrm{Cov}}
\DeclareMathOperator{\var}{\mathrm{Var}}

\DeclareMathOperator{\KL}{\mathrm{KL}}

\allowdisplaybreaks[4]
\begin{document}

\title{\textbf{Bayesian Information Criterion for General Hidden Markov Models: Consistency and Optimal Error Exponents}}
\author[1]{Cheng-Der Fuh}
\author[2]{Tianxiao Pang}
\affil[1]{Graduate Institute of Statistics, National Central University, Taoyuan 320317, Taiwan \protect\\ \texttt{cdffuh@gmail.com}}
\affil[2]{School of Mathematical Sciences, Zhejiang University, Hangzhou 310058, P. R. China \protect\\ \texttt{txpang@zju.edu.cn}}
\date{}
\maketitle

\begin{abstract}
General hidden Markov models (GHMMs) subsume Markov-switching processes, GARCH, stochastic volatility models, recurrent neural networks and temporal restricted Boltzmann machines. Since the likelihood integrates over latent states, it is not a sum of independent random variables, so standard asymptotics for independent samples or finite-state chains do not carry over. The Akaike information criterion (AIC) was recently analysed in GHMMs through the Markovian iterated function system (MIFS) representation, but a rigorous justification of the Bayesian information criterion (BIC) was missing.

Under verifiable regularity conditions built on MIFS theory, we Laplace-approximate the marginal likelihood, derive the BIC penalty $q\log n$, and establish strong consistency of the BIC selector for nested GHMMs. The two error rates are of different orders. Underfitting decays exponentially, at a rate $I_k$ given by an explicit Chernoff-type exponent, which no consistent penalized-likelihood selector can improve; overfitting decays only polynomially, at rate $n^{-(q_k-q_{k^*})/2}(\log n)^{(q_k-q_{k^*})/2-1}$, with $q_k$ and $q_{k^*}$ the parameter counts of the candidate and of the smallest correct model. Consequences include a convergence rate for the maximum likelihood estimator, a sharper statement of AIC's inconsistency, and an analysis of local alternatives. A Monte Carlo study on a Markov-switching autoregression confirms both rates: underfitting like $\exp\{-nI_k\}$ and overfitting like $n^{-(q_k-q_{k^*})/2}(\log n)^{(q_k-q_{k^*})/2-1}$.
\end{abstract}


\noindent \textbf{MSC2020 Subject Classification:} 62M10, 62B10, 62F12.

\section{Introduction}\label{sec:intro}

Hidden Markov models (HMMs) constitute a fundamental class of stochastic time-series models with latent, unobserved state processes, and have been widely  applied in speech and signal processing~\citep{ephraim2002hidden}, quantitative finance~\citep{macdonald2016hidden}, bioinformatics~\citep{eddy1998profile} and machine learning~\citep{ghahramani2001introduction}. Classical finite-state HMMs have been investigated extensively, including parameter estimation, limit theorems, hypothesis testing and model-selection methodology. Nevertheless, many real-world time series cannot be described satisfactorily under a finite-state assumption: regime shifts in macro-financial data~\citep{hamilton1994time,ryden1998stylized}, volatility clustering~\citep{engle1982autoregressive}, and dynamics generated by neural networks~\citep{sompolinsky1988chaos} all call for a latent chain that evolves on a general state space. General hidden Markov models (GHMMs), also called general state-space hidden Markov models, relax the finite-state constraint accordingly, and subsume Markov-switching time series, stochastic-volatility models, ARMA-GARCH-type processes and dynamical systems induced by recurrent neural networks~\citep{fuh2006efficient}.

Compared with finite-state HMMs, statistical inference for GHMMs poses substantial theoretical challenges. The likelihood involves high-dimensional integration over all latent trajectories, and the log-likelihood is not a sum of independent and identically distributed (i.i.d.) random variables, so the classical large-sample theory for i.i.d. observations is not directly applicable. Important progress originates from~\citet{fuh2006efficient}\footnote{The derivative gap is established in~\citet{fuh2024asymptotic}.}, wherein the log-likelihood is represented as an additive functional of a Markovian iterated function system (MIFS). This representation yields verifiable drift-type regularity conditions under which strong laws of large numbers (SLLNs) and consistency of the maximum-likelihood estimator (MLE) can be established; rates of convergence for MIFS-driven processes are studied in~\citet{fuh2021asymptotic}, and the asymptotic distribution of the MLE for general Markov-switching models is obtained in~\citet{fuh2024asymptotic}. Related asymptotic results for general state-space models with conditionally independent observations go back to~\citet{bickel1998asymptotic}.

Model selection is an essential step in practical time-series modeling. The two most widely used penalized-likelihood criteria are the Akaike information criterion (AIC)~\citep{akaike1974new} and the Bayesian information criterion (BIC)~\citep{schwarz1978estimating}. AIC aims at minimizing prediction risk through a bias correction of the empirical log-likelihood, whereas BIC is derived from a Laplace approximation of the Bayesian marginal likelihood and is well known for its consistency. Both are closely connected with the minimum description length (MDL) principle~\citep{rissanen1978modeling,barron1998minimum} and Bayes factors~\citep{newton1994approximate,kass1995bayes}. For i.i.d. data and standard Markov time series, the large-sample theory of both criteria is well established~\citep{nishii1988maximum,csiszar2000consistency}.

For hidden-Markov-type models, existing results are mostly confined to classical HMMs, in which observations are conditionally independent given the latent states. Order estimation for such models has a long history. Consistency of the number of states was obtained by universal-coding arguments in~\citet{finesso1990consistent} and~\citet{ziv1992estimating}, and by penalized-likelihood methods in~\citet{leroux1992maximum},~\citet{ryden1995estimating} and~\citet{mackay2002estimating}; likelihood-ratio and MDL methods for order selection were developed by~\citet{gassiat2000likelihood} and~\citet{chambaz2009mdl}, with analogous results for mixture models in~\citet{chen2009order} and~\citet{hui2015order}. On the Bayesian side,~\citet{rousseau2011asymptotic} and~\citet{gassiat2014posterior} describe the limiting behavior of the posterior distribution when the number of states is unknown.~\citet{yonekura2021asymptotic} studied nested model selection for general state-space classical HMMs and proved that BIC and the Bayesian model evidence are strongly consistent whereas AIC fails to be even weakly consistent. The setup of~\citet{yonekura2021asymptotic}, however, excludes the broader GHMM class, in which observations may depend on both the latent state and lagged observations; consequently, their results do not cover GARCH, recurrent-neural-network-driven dynamics or temporal restricted Boltzmann machines.

Recently,~\citet{fuh2024kullback} investigated AIC for GHMMs within the MIFS framework. Under the drift and smoothness conditions inherited from~\citet{fuh2006efficient}, they justified the penalty $2q$, where $q$ is the dimension of the parameter, from the point of view of bias correction for the Kullback--Leibler risk, proved that the Kullback--Leibler divergence in a GHMM is characterized by an expectation under the invariant measure of an enlarged Markov chain, established the local quadratic expansion of the divergence in terms of the Fisher information matrix, and showed that AIC is not strongly consistent for nested GHMM selection. Despite this progress, BIC, one of the primary tools for consistent model identification, still lacks a rigorous justification in the full GHMM setting.

Obtaining such a justification is not a mere reprise of the i.i.d. argument. A valid Laplace approximation for GHMMs requires careful control of several non-trivial ingredients: ergodicity of the joint latent-observation process through weight-function drift conditions, uniform moment bounds for high-order derivatives of the log-likelihood, smoothness of the transition and emission densities, and non-singularity of the asymptotic Fisher information matrix. Many regularity conditions that hold automatically for i.i.d. models or finite-state HMMs fail in general state-space GHMMs, so the existing theory of BIC cannot be imported directly.

Moreover, even in the classical HMM setting, the literature has so far established consistency only, and has left open the quantitative question of {\it how fast} the selected index converges to the true one. The exceptions are the finite-alphabet order-estimation results of~\citet{gassiat2003optimal}, who derive optimal error exponents for penalized order estimators of hidden Markov chains, together with the related redundancy bounds of~\citet{kieffer1993strongly} and~\citet{liu1994order}. Those exponents are obtained from finite-alphabet large-deviation and universal-coding arguments, in which the likelihood is a function of empirical transition counts; in general state-space GHMMs, the likelihood is instead an additive functional of an MIFS, and no analogue of these exponents has been available. Two classical devices are needed on the way: the Wilks phenomenon~\citep{wilks1938large} for the overfitting direction, and a Chernoff-type large-deviation bound for the log-likelihood ratio~\citep{chernoff1952measure} for the underfitting direction. Neither device has so far been established for GHMMs.

The present paper fills both gaps, and our contributions are as follows. 
\begin{enumerate}[(i)]
  \item \emph{Laplace approximation and BIC.} Under regularity conditions expressed through the MIFS representation, we perform a Laplace approximation of the Bayesian marginal likelihood for GHMMs with a smooth prior and rigorously derive
\[
\mathrm{BIC}=-2\ell(\hat{\bth}_n;\bY_{0:n})+q\log n,
\]
where $\hat{\bth}_n$ is the MLE and $q$ is the dimension of the parameter (Theorem~\ref{thm:laplace}). 

  \item \emph{Strong consistency.} For a nested sequence of GHMMs $\mathbb{M}_1\subset\cdots\subset\mathbb{M}_p$, we prove that the BIC selector $\hat{k}_n$ is strongly consistent\footnote{An illustrative example of a nested sequence of GHMMs is given in Section~\ref{sec:sim}.}, i.e., $\hat{k}_n\to k^*$ almost surely, where $k^*$ indexes the smallest correct model (Theorem~\ref{thm:consistency}). 
    
  \item \emph{Convergence rates.} We quantify the speed of this convergence. For $k<k^*$ the probability that the misspecified model $\mathbb{M}_k$ beats the true one decays exponentially,
\[
\lim_{n\to\infty}\frac{1}{n}\log\pr^{\bth^*}(\mathrm{BIC}_n(\mathbb{M}_k)\leq \mathrm{BIC}_n(\mathbb{M}_{k^*}))=-I_k<0,
\]
where $I_k$ is a Chernoff-type exponent built from the log-likelihood-ratio functional of the GHMM; this controls the underfitting error of the selector, which is at most $\exp\{-n(I_k+o(1))\}$ (Theorem~\ref{thm:rate-under}). For $k>k^*$ the overfitting probability is polynomial,
\[
\pr^{\bth^*}(\hat{k}_n=k)\asymp n^{-(q_k-q_{k^*})/2}(\log n)^{(q_k-q_{k^*})/2-1},
\]
where $q_k$ is the number of parameters of model $\mathbb{M}_k$; the upper bound holds for every $k>k^*$, and the matching lower bound, together with the explicit constant supplied by the tail of a chi-square distribution, is proved for $k=k^*+1$ (Theorem~\ref{thm:rate-over}). This is the polynomial rate familiar from the Wilks phenomenon~\citep{wilks1938large}. 

  \item \emph{Optimality and the rate frontier.} We show that $I_k$ is the largest exponent attainable by {\it any} consistent penalized-likelihood selector, so that BIC is exponent-optimal on the underfitting side, and that the penalty coefficient alone determines the polynomial exponent on the overfitting side (Proposition~\ref{prop:frontier}). The BIC penalty corresponds to the unique coefficient for which the criterion is asymptotically equivalent to $-2$ times the log evidence. We also record a sharpened statement of the inconsistency of AIC, a summability criterion for the Borel--Cantelli argument, and a local-alternative analysis. 
    
  \item \emph{Numerical evidence.} A Monte Carlo study on a two-state Markov-switching autoregression, which is regularly nested in the lag order, reproduces both rates: the overfitting frequency decays like $n^{-(q_k-q_{k^*})/2}(\log n)^{(q_k-q_{k^*})/2-1}$ with the predicted logarithmic correction, and the underfitting frequency decays exponentially at the rate $I_k$ estimated from the data.
\end{enumerate}

The theory covers a broad collection of examples: Markov-switching models, ARMA, GARCH, stochastic volatility, recurrent neural networks and temporal restricted Boltzmann machines, for which the required conditions are known to hold~\citep{fuh2024kullback}.

The remainder of the paper is organized as follows. Section~\ref{sec:model} introduces the model, the MIFS representation and the regularity conditions. Section~\ref{sec:derivation} derives the BIC through the Laplace approximation. Section~\ref{sec:consistency} proves strong consistency for nested models. Section~\ref{sec:rates} contains the new convergence-rate analysis, Section~\ref{sec:sim} reports the Monte Carlo study, and Section~\ref{sec:conclusion} concludes.

\section{Model, MIFS representation and regularity conditions}\label{sec:model}

\subsection{General hidden Markov models}

We first introduce the notation adopted throughout the paper. Scalars are denoted by plain letters such as $\theta$, vectors and matrices by bold letters such as $\bth$, spaces and sets by calligraphic letters such as $\mathcal{X}$, and standard numerical spaces by blackboard-bold letters such as $\mathbb{R}$.

We follow the definition of~\citet{fuh2006efficient}. Let $\bth=(\theta_1,\ldots,\theta_q)^t\in\Theta\subset\mathbb{R}^q$ be the parameter, where $t$ stands for the transpose and $\Theta$ is the parameter space of $\bth$. Write $\pr=\pr^{\bth}$ for the probability measure under parameter $\bth$, and $\ep=\ep^{\bth}$ for the corresponding expectation. Let $\bX_{0:\infty}=\{\bX_0,\bX_1,\ldots\}$ be a Markov chain taking values in a general state space $\mathcal{X}$, with transition probability kernel $p(\bx,\cdot):=p_{\bth}(\bx,\cdot)=\pr^{\bth}(\bX_1\in\cdot\mid\bX_0=\bx)$, and stationary probability measure $\pi(\cdot):=\pi_{\bth}(\cdot)$ with respect to a $\sigma$-finite measure $Q$ on $\mathcal{X}$. Let $\bY_{0:n}=\{\bY_0,\bY_1,\ldots,\bY_n\}$ denote the sequence of observations, where $\bY_i\in\mathbb{R}^d$. Conditionally on $\bX_i$ and $\bY_{i-1}$, $\bY_i$ is independent of all other random variables. For $i\geq 1$, let $f(\cdot;\bth\mid\bx,\by)$ be the probability density function (pdf) of $\bY_i$ conditional on $\bX_i=\bx$ and $\bY_{i-1}=\by$, with respect to a $\sigma$-finite measure $\tilde Q$ on $\mathbb{R}^d$; let $f(\cdot;\bth\mid\bx_0)$ denote the pdf of $\bY_0$ conditional on $\bX_0=\bx_0$. When $\mathcal{X}$ is finite and $\bY_i$'s are conditionally independent given the $\bX_i$'s, this specification reduces to the classical HMM.

For observations $\bY_{0:n}$ with $n\geq 1$, the full likelihood is
\begin{align}\label{eqn:lik}
L(\bth;\bY_{0:n})
=& \int_{\bx_0\in\mathcal{X}}\int_{\bx_1\in\mathcal{X}}\cdots\int_{\bx_n\in\mathcal{X}}\pi_{\bth}(\bx_0) f(\bY_0;\bth\mid\bx_0) \nonumber\\
& \times\prod_{i=1}^n p_{\bth}(\bx_{i-1},\bx_i)f(\bY_i;\bth\mid\bx_i,\bY_{i-1}) Q(\mathrm{d}\bx_n)\cdots Q(\mathrm{d}\bx_1)Q(\mathrm{d}\bx_0).
\end{align}
For $n=0$, the likelihood is 
\[
\int_{\bx_0\in\mathcal{X}}\pi_{\bth}(\bx_0)f(\bY_0;\bth\mid\bx_0)Q(\mathrm{d}\bx_0).
\]
We initialize the Markov chain at its stationary distribution $\pi_{\bth}$ for convenience; any suitable initial distribution yields identical asymptotic results. Define the MLE of $\bth$ as 
\[
\hat{\bth}_n:=\argmax_{\bth\in\Theta}L(\bth;\bY_{0:n}),
\]
and $\ell(\bth;\bY_{0:n}):=\log L(\bth;\bY_{0:n})$ for the log-likelihood.

\subsection{The MIFS representation}

Before introducing the MIFS representation, we present some notation that will be used in the remainder of this paper. We write $A_{i:j}=\{A_i,\ldots,A_j\}$ for $-\infty\leq i\leq j\leq \infty$. For a matrix $\bm{C}$, $\lambda_{\min}(\bm{C})$ and $\lambda_{\max}(\bm{C})$ denote its minimal and maximal eigenvalues, respectively; $\|\cdot\|$ denotes the Euclidean norm for vectors and the Frobenius norm for matrices, with the interpretation clear from the context. For nonnegative sequences $\{a_n, n\geq 1\}$ and $\{b_n, n\geq 1\}$, we write $a_n\lesssim b_n$ if $a_n\leq C b_n$ for some positive constant $C$ independent of $n$, $a_n\asymp b_n$ whenever $0<\liminf_{n\to \infty} a_n/b_n\leq \limsup_{n\to \infty} a_n/b_n<\infty$, and $a_n\sim b_n$ if $a_n/b_n\to 1$ as $n\to \infty$. For expectation operators, $\ep_{\bx}=\ep_{\bx}^{\bth}$ stands for expectation under $\pr^{\bth}$ with initial state ${\bX}_0=\bx$, and $\ep_{\bx,\by}^{\bth}$ is the expectation under $\pr^{\bth}$ conditioned on $(\bX_0,\bY_0)=(\bx,\by)$. For any Markov chain $\Gamma_{0:\infty}$ and measurable function $h$, $\ep_{\Pi}^{\bth}[h(\Gamma_0)]$, $\var_{\Pi}^{\bth}[h(\Gamma_0)]$ and $\cov_{\Pi}^{\bth}[h(\Gamma_0)]$ denote the expectation, variance and covariance, respectively, of $h(\Gamma_0)$ under $\pr^{\bth}$ when the initial distribution of $\Gamma_{0:\infty}$ is its stationary probability measure. For differentiation, recall $\bth=(\theta_1,\ldots,\theta_q)^t$. For $1\leq j\leq q$ and integer $k\geq 1$, let $D_j$ denote the partial derivative with respect to $\theta_j$, and $D_j^k$ the $k$th-order partial derivative. For a given non-negative integer vector $\bnu=(\nu_1,\ldots,\nu_q)$, we write $|\bnu|=\nu_1+\cdots+\nu_q$, $\bnu!=\nu_1!\cdots\nu_q!$, and let $D^{\bnu}=D_1^{\nu_1}\cdots D_q^{\nu_q}$ denote the $\bnu$-th derivative with respect to $\bth$. Let $\mathcal{N}_\delta(\bth):=\{\bth^{'}:\|\bth^{'}-\bth\|\leq \delta\}$ be the closed $\delta$-neighborhood of $\bth$ with $\delta>0$. Finally, we write $\mathbf{I}_k$ for the identity matrix of order $k$, $1_{\{\cdot\}}$ for the indicator function, and $C,c,c'$ for positive constants whose values may change from line to line and which do not depend on $n$. Unless otherwise stated, all limits in this paper are taken as $n\to \infty$.

\citet{fuh2006efficient} represents $\ell(\bth;\cdot)$ as an additive functional of an MIFS. Consider the function space
\[
\mathcal{M}=\left\{h \Bigm| h: \mathcal{X}\to\mathbb{R} \text{ is } Q-\text{measurable}, \int_{\bx\in\mathcal{X}} |h(\bx)| Q(\mathrm{d}\bx)<\infty \text{ and } \sup_{\bx\in\mathcal{X}}|h(\bx)|<\infty\right\}.
\]
Define the random function $\mathbf{P}_{\bth}(\bY_0)$ by
\begin{align}\label{eq:2.3}
\mathbf{P}_{\bth}(\bY_0)(h(\bx))=f(\bY_0;\bth\mid\bx)h(\bx),
\end{align}
and, for $i=1,\ldots,n$, the random functions $\mathbf{P}_{\bth}(\bY_i)$ on $(\mathcal{X}\times\mathbb{R}^d)\times\mathcal{M}$ by
\begin{align}\label{eq:2.4}
\mathbf{P}_{\bth}(\bY_i)(h(\bx))=\int_{\bs\in\mathcal{X}}p_{\bth}(\bs,\bx)f(\bY_i;\bth\mid\bx,\bY_{i-1})h(\bs)Q(\mathrm{d}\bs).
\end{align}
The operator in~\eqref{eq:2.4} uses the reverse transition density, which generalizes the corresponding construction for HMMs; see~(1.5) in~\citet{fuh2003sprt}. Strictly speaking, the notation $\mathbf{P}_{\bth}(\bY_i)$ in~\eqref{eq:2.4} should be $\mathbf{P}_{\bth}(\bY_i,\bY_{i-1})$, and we abuse notation slightly. The composition of two random functions is
\begin{align*}
& \mathbf{P}_{\bth}(\bY_{i+1})\circ\mathbf{P}_{\bth}(\bY_i)(h(\bx)) \\
=& \int_{\bz\in\mathcal{X}}p_{\bth}(\bz,\bx)f(\bY_{i+1};\bth\mid\bx,\bY_i)\mathbf{P}_{\bth}(\bY_i)(h(\bz))Q(\mathrm{d}\bz),\qquad i=0,1,\ldots,n-1.
\end{align*}
Set
\begin{align}\label{mn}
\bM_n^0:=\bM_n^0(\bth):=\mathbf{P}_{\bth}(\bY_n)\circ\cdots\circ\mathbf{P}_{\bth}(\bY_1)\circ\mathbf{P}_{\bth}(\bY_0)(\pi_{\bth}),
\end{align}
and $\langle h\rangle:=\int_{\bx\in\mathcal{X}}h(\bx)Q(\mathrm{d}\bx)$. Then
\begin{align}\label{eq:additive}
\ell(\bth;\bY_{0:n})
=\log\langle\bM_n^0\rangle
=\sum_{i=1}^n\log\frac{\langle\bM_i^0\rangle}{\langle\bM_{i-1}^0\rangle}+\log\langle\bM_0^0\rangle
=:\sum_{i=1}^ng^0(\bM_i^0,\bM_{i-1}^0)+g_0^0(\bM_0^0),
\end{align}
where
\[
g^0(\bM_i^0,\bM_{i-1}^0)=\log\frac{\langle\bM_i^0\rangle}{\langle\bM_{i-1}^0\rangle},\qquad g_0^0(\bM_0^0)=\log\langle\bM_0^0\rangle.
\]
Thus $\ell(\bth;\cdot)$ is an additive functional of the process $\{((\bX_n,\bY_n),\bM_n^0), n\geq 0\}$, which is an ergodic Markov chain induced by the MIFS~\eqref{mn} on $(\mathcal{X}\times\mathbb{R}^d)\times\mathcal{M}$ under some regularity conditions; the rate of convergence to its invariant measure is studied in~\citet{fuh2021asymptotic}.

\begin{remark}[Completeness and separability of $\mathcal{M}$]\label{rem:M-space}
Endowed with the supremum norm $\|h\|_\infty:=\sup_{\bx\in\mathcal{X}}|h(\bx)|$, the space $\mathcal{M}$ is not necessarily complete or separable. For $\mathcal{X}=\mathbb{N}$ with $Q$ the counting measure, the functions $h_n(k)=1_{\{k\leq n\}}/k$ belong to $\mathcal{M}$ and are Cauchy in $\|\cdot\|_\infty$ with limit $k\mapsto 1/k\notin\mathcal{M}$, so $\mathcal{M}$ is not complete; for $\mathcal{X}=\mathbb{R}$ with $Q$ the Lebesgue measure, the uncountable family $\{1_{[x,x+1]}: x\in\mathbb{R}\}$ consists of functions in $\mathcal{M}$ at pairwise $\|\cdot\|_\infty$-distance $1$, so $\mathcal{M}$ is not separable. If $Q(\mathcal{X})<\infty$, then $\mathcal{M}$ is complete (being the space of bounded measurable functions), but it is still not separable: for $\mathcal{X}=[0,1]$ with $Q$ the Lebesgue measure, the family $\{1_{[0,t]}: 0\leq t\leq 1\}$ has pairwise $\|\cdot\|_\infty$-distance $1$. The process $\{((\bX_n,\bY_n),\bM_n^0), n\geq 0\}$ is accordingly understood as a Markov chain on an invariant subspace of $\mathcal{M}$ rather than on all of $\mathcal{M}$.

Three choices of such a subspace are available.
\begin{enumerate}[(i)]
  \item One may take an invariant subspace $\mathcal{M}^w\subseteq\mathcal{M}$ that is closed in the weighted space $L^1(wQ):=\{h: \mathcal{X}\to\mathbb{R}\text{ measurable}, \|h\|_{L^1(wQ)}:=\int_{\mathcal{X}}|h(\bx)|w(\bx)Q(\mathrm{d}\bx)<\infty\}$; here $w$ denotes a weight function on $\mathcal{X}$ (for instance $w(\bx):=w(\bx,\by_0)$ obtained from the weight function of Condition~\ref{Cond:ergodic} below at a fixed $\by_0\in\mathbb{R}^d$). Since $L^1(wQ)$ is complete and, when the $\sigma$-algebra of $\mathcal{X}$ is countably generated, separable, $\mathcal{M}^w$ is complete and separable for the metric induced by $\|\cdot\|_{L^1(wQ)}$ (the $w$-metric); see the footnote in Remark~\ref{rem:uslln}.
      
  \item Suppose that $\mathcal{X}$ is a compact subset of $\mathbb{R}^p$ (more generally, a compact smooth manifold) and that $Q(\mathcal{X})<\infty$. Then $\mathcal{M}_1:=C^1(\mathcal{X})$ is a separable Banach space for the norm $\|h\|_{C^1}:=\|h\|_\infty+\|\nabla h\|_\infty$ where $\nabla h$ denotes the gradient of $h$ with respect to the state variable: completeness follows from the standard uniform-convergence result for $C^1$ functions: if $\{h_n, n\geq 1\}$ is Cauchy in this $C^1$ norm, then $h_n$ and $\nabla h_n$ converge uniformly, and the resulting limit is continuously differentiable; separability follows because polynomials with rational coefficients are dense in $C^1(\mathcal{X})$ (on a compact smooth manifold, the same holds with smooth functions that are polynomials in local charts). If, in addition, $\pi_{\bth}$, $p_{\bth}$ and $f$ are continuously differentiable in the state variables with uniformly bounded derivatives, and $\pi_{\bth}\in\mathcal{M}_1$, then each operator $\mathbf{P}_{\bth}(\bY_i)$ maps $\mathcal{M}_1$ into itself (differentiation under the integral sign, justified by the integrability of $h$), so that $\mathcal{M}_1$ is an invariant subspace. The process $\{((\bX_n,\bY_n),\bM_n^0), n\geq 0\}$ is then a Markov chain on the Polish space $\mathcal{X}\times\mathbb{R}^d\times\mathcal{M}_1$, and the ergodic theory and limit theorems developed in~\citet{fuh2021asymptotic}, which require a complete separable metric space, can be applied.

  \item If $\mathcal X$ is a nonempty open subset of $\mathbb{R}^p$, the space $C_b^1(\mathcal X)$, consisting of bounded continuously differentiable functions with bounded first derivatives, is generally nonseparable under the supremum norm. Indeed, it contains an isometric copy of $\ell^\infty$ (the Banach space of bounded real sequences under the supremum norm), which can be constructed using smooth bump functions with pairwise disjoint, locally finite supports. To obtain a complete function space, one may instead consider the weighted smooth space $\mathcal{M}_1^w:=\{h\in C^1(\mathcal X): \|h\|_{w,C^1}:=\sup_{\bx\in\mathcal{X}}(|h(\bx)|+\|\nabla h(\bx)\|)/(1+w(\bx))<\infty\}$, where $w: \mathcal{X}\to [1,\infty)$ is continuous and has compact sublevel sets, that is, $\{\bx: w(\bx)\leq k\}$ is compact for every $k\geq 1$. Under these assumptions, $\mathcal{M}_1^w$, equipped with the weighted $C^1$ norm, is a Banach space. Moreover, provided the transition operator $\mathbf{P}_{\bth}(\bY_i)$ preserves continuous differentiability and satisfies the appropriate weighted growth and derivative bounds, the drift condition in Condition~\ref{Cond:ergodic}\eqref{Cond:ergodic:part4} can be used to establish its invariance on $\mathcal{M}_1^w$.

      The space $\mathcal{M}_1^w$ is, in general, nonseparable. Indeed, smooth bump functions supported on suitably chosen pairwise disjoint balls escaping to infinity can be normalized to yield an isometric copy of $\ell^\infty$. A separable alternative is the closed subspace $\mathcal{M}_{1,0}^w:=\{h\in\mathcal{M}_1^w: (|h(\bx)|+\|\nabla h(\bx)\|)/(1+w(\bx))\to 0\text{ as }w(\bx)\to \infty\}$. When $\mathcal{X}$ is an open subset of $\mathbb{R}^p$ and $w$ has compact sublevel sets, this subspace is separable under the weighted $C^1$ norm. It therefore provides a suitable Polish function space whenever the transition operator $\mathbf{P}_{\bth}(\bY_i)$ also preserves $\mathcal{M}_{1,0}^w$.
\end{enumerate}

None of the results in this paper requires assumptions stronger than the standing conditions already imposed. Our arguments rely only on the drift and moment bounds in Section~\ref{subsec:conditions}, together with the limit theorems for MIFS additive functionals established in~\citet{fuh2006efficient} and~\citet{fuh2021asymptotic}. In~\citet{fuh2006efficient}, the potential nonseparability of $\mathcal{M}$ is addressed through a direct convergence argument, without requiring separability. In contrast,~\citet{fuh2021asymptotic} assumes that the underlying state space is a complete separable metric space, a requirement that can be met by the function-space formulations in cases~(i)--(iii). In particular, case~(ii) provides an explicit separable function space under the additional assumption of state-smoothness of the transition densities. When this smoothness assumption is unavailable, case~(i) remains the appropriate formulation, and the direct convergence arguments of~\citet{fuh2006efficient} apply.
\end{remark}

The same construction applied to the derivatives of the likelihood yields an additive representation for $D^{\bnu}\ell$, and this is the key device that makes the Laplace expansion of Section~\ref{sec:derivation} possible in full generality.

It is important for what follows to be precise about the limit of $n^{-1}\ell(\bth;\bY_{0:n})$. Suppose the data are generated by the GHMM with parameter $\bth^{\natural}$ (not necessarily equal to any element of $\Theta$). For each fixed $\bth$, the process $\{((\bX_n,\bY_n),\bM_n^0(\bth)), n\geq 0\}$ is ergodic under $\pr^{\bth^{\natural}}$ subject to some regularity conditions, so the SLLN gives
\begin{align}\label{eq:limit-functional}
\lim_{n\to\infty}\frac{1}{n}\ell(\bth;\bY_{0:n})=\Psi(\bth^{\natural};\bth):=\ep^{\bth^{\natural}}_{\Pi}[g^0(\bM_1^0(\bth),\bM_0^0(\bth))]\qquad \pr^{\bth^{\natural}}\text{-a.s.}
\end{align}
The functional $\Psi(\bth^{\natural};\cdot)$ is the relevant limit function. By Theorem 2 of~\citet{fuh2024kullback}, for two parameters $\bth$ and $\bth'$, the Kullback--Leibler divergence is
\begin{align}\label{eq:KL-def}
\KL(\bth,\bth'):=\lim_{n\to\infty}\frac{\ell(\bth;\bY_{0:n})-\ell(\bth';\bY_{0:n})}{n},\qquad \pr^{\bth}\text{-a.s.},
\end{align}
the limit existing by virtue of the ergodic theorem. Combining~\eqref{eq:limit-functional} with~\eqref{eq:KL-def} gives
\begin{align}\label{eq:KL-representation}
\KL(\bth,\bth')=\Psi(\bth;\bth)-\Psi(\bth;\bth')\geq 0.
\end{align}
Consequently, $\Psi(\bth^{\natural};\cdot)$ is maximized at
\[
\bth^*=\bth^*(\bth^{\natural}):=\argmax_{\bth\in\Theta}\Psi(\bth^{\natural};\bth)=\argmin_{\bth\in\Theta}\KL(\bth^{\natural},\bth),
\]
which is the parameter of the model closest to the truth in the Kullback--Leibler sense; the second equality following from~\eqref{eq:KL-representation}. Note that $\bth^*$ need not equal the data-generating value $\bth^{\natural}$; so far no assumption is made that the data-generating GHMM belongs to the parametric family $\{\pr^{\bth}:\bth\in\Theta\}$.

Under the model-correctness condition (Condition~\ref{Cond:model_correctness} below), $\bth^{\natural}=\bth^*$ and $\Psi(\bth^*;\bth)\leq \Psi(\bth^*;\bth^*)$ for every $\bth\in\Theta$, with equality if and only if $\bth=\bth^*$ by identifiability (Condition~\ref{Cond:identifiability} below); we therefore simply write $\Psi(\bth):=\Psi(\bth^*;\bth)$ from Section~\ref{subsec:conditions} onwards. Note that the ``diagonal'' functional $\ep^{\bth}_{\Pi}[g^0(\bM_1^0(\bth),\bM_0^0(\bth))]$ used in parts of~\citet{fuh2024kullback} is a different object and is {\it not} the limit of $n^{-1}\ell(\bth;\cdot)$ under $\pr^{\bth^*}$ unless $\bth=\bth^*$; the correct limit is $\Psi(\bth^*;\bth)$. This distinction is essential in Section~\ref{sec:rates}, where the Kullback--Leibler gap between the truth and a misspecified model determines the exponential rate.

\subsection{Regularity conditions}\label{subsec:conditions}

We now list the conditions used in the paper. Conditions~\ref{Cond:compact}--\ref{Cond:moment} are the drift and moment conditions that yield the SLLN for the log-likelihood; Condition~\ref{Cond:identifiability} is the identifiability condition; Condition~\ref{Cond:singleton} requires the maximizer to be an interior point of $\Theta$ (its uniqueness being guaranteed by Condition~\ref{Cond:identifiability}), which yields the strong consistency of the MLE; Conditions~\ref{Cond:derivative:MC}--\ref{Cond:derivative:obser2} extend some of them to derivatives.

Write 
\[
\nu_{\bth}(\mathrm{d}\bx',\mathrm{d}\by'):=\pi_{\bth}(\bx')f(\by';\bth\mid\bx')Q(\mathrm{d}\bx')\tilde{Q}(\mathrm{d}\by')
\]
for the stationary law of the pair $(\bX_n,\bY_n)$ under $\bth$, and, for the one- and two-step likelihoods appearing in Condition~\ref{Cond:moment} below,
\[
\ell_0(\bth):=\log\int_{\bx_0\in\mathcal{X}}\pi_{\bth}(\bx_0)f(\bY_0;\bth\mid\bx_0)Q(\mathrm{d}\bx_0),
\]
and
\[ 
\ell_{01}(\bth):=\log\int_{\bx_0\in\mathcal{X}}\int_{\bx_1\in\mathcal{X}}\pi_{\bth}(\bx_0)p_{\bth}(\bx_0,\bx_1)f(\bY_0;\bth\mid\bx_0)f(\bY_1;\bth\mid\bx_1,\bY_0)Q(\mathrm{d}\bx_1)Q(\mathrm{d}\bx_0).
\]

\begin{condition}\label{Cond:compact}
$\Theta$ is a compact subset of $\mathbb{R}^q$.
\end{condition}

\begin{condition}\label{Cond:ergodic}
\begin{enumerate}[(1)]
  \item\label{Cond:ergodic:part1} The Markov chain $\{(\bX_n,\bY_n), n\geq 0\}$ is aperiodic, irreducible and satisfies
\[
\lim_{n\to\infty}\sup_{\substack{(\bx,\by)\in\mathcal{X}\times\mathbb{R}^d\\ |h|\leq w}}\frac{1}{w(\bx,\by)}\left|\ep_{\bx,\by}^{\bth}[h(\bX_n,\bY_n)]-\int_{\mathcal{X}\times\mathbb{R}^d}h(\bx',\by') \nu_{\bth}(\mathrm{d}\bx',\mathrm{d}\by')\right|=0,
\]
and
\[
\sup_{(\bx,\by)\in\mathcal{X}\times\mathbb{R}^d}\frac{\ep_{\bx,\by}^{\bth}[w(\bX_m,\bY_m)]}{w(\bx,\by)}<\infty,
\]
with a weight function $w(\cdot,\cdot):\mathcal{X}\times\mathbb{R}^d\to[1,\infty)$ and some $m\geq 1$.

  \item\label{Cond:ergodic:part2} Assume
\begin{align}\label{C1-3a}
\sup_{\bx\in\mathcal{X}}\pi_{\bth}(\bx)<\infty,\qquad \sup_{\bx_0,\bx\in\mathcal{X}}p_{\bth}(\bx_0,\bx)<\infty,
\end{align}
and
\begin{align}\label{C1-3}
\sup_{\bx_0\in\mathcal{X}}f(\by_0;\bth\mid\bx_0)<\infty,\qquad \sup_{\bx\in\mathcal{X}}f(\by_1;\bth\mid\bx,\by_0)<\infty
\end{align}
for all $\by_0,\by_1\in\mathbb{R}^d$.

  \item\label{Cond:ergodic:part3} Since $Q$ is $\sigma$-finite, there exist pairwise disjoint $\mathcal{X}_k$'s with $\mathcal{X}=\cup_{k=1}^{\infty}\mathcal{X}_k$ and $0<Q(\mathcal{X}_k)<\infty$. Assume
\begin{align}\label{C1-5}
\ep^{\bth}\left[\sum_{k=1}^{\infty}\frac{1}{2^k}\sup_{\bx\in\mathcal{X}_k}f(\bY_1;\bth\mid\bx,\by_0)\right]<\infty
\end{align}
for all $\by_0\in\mathbb{R}^d$.

  \item\label{Cond:ergodic:part4} Let
\[
\tilde f(\by_0,\by_1;\bth,\delta)=\sup_{\bth'\in\mathcal{N}_\delta(\bth)}
\sup_{\bx\in\mathcal{X}}\int_{\bx_0\in\mathcal{X}}p_{\bth'}(\bx_0,\bx)f(\by_1;\bth'\mid\bx,\by_0)Q(\mathrm{d}\bx_0),
\]
and assume that there exist $\delta>0$ and $m\geq 1$ such that
\begin{align}\label{C1-6}
\sup_{(\bx,\by)\in\mathcal{X}\times\mathbb{R}^d}\ep^{\bth}_{\bx,\by}\left[ \log\left(\tilde f(\by,\bY_1;\bth,\delta)\prod_{i=1}^{m-1}\tilde f(\bY_i,\bY_{i+1};\bth,\delta)\frac{w(\bX_m,\bY_m)}{w(\bx,\by)} \right)\right]<0,
\end{align}
and
\begin{align}\label{C1-7}
\sup_{(\bx,\by)\in\mathcal{X}\times\mathbb{R}^d}\ep^{\bth}_{\bx,\by}\left[\tilde f(\by,\bY_1;\bth,\delta)\frac{w(\bX_1,\bY_1)}{w(\bx,\by)}\right]<\infty.
\end{align}
\end{enumerate}
\end{condition}

\begin{condition}\label{Cond:smooth}
For all $\bx_0,\bx\in\mathcal{X}$ and $\by_0,\by_1\in\mathbb{R}^d$, the functions $\pi_{\bth}(\bx_0)$, $p_{\bth}(\bx_0,\bx)$, $f(\by_0;\bth\mid\bx)$ and $f(\by_1;\bth\mid\bx,\by_0)$ have $r$th-order continuous derivatives with respect to $\bth$.
\end{condition}

\begin{condition}\label{Cond:moment}
For all $\bnu$ with $0\leq |\bnu|\leq r$ and $\bth\in\Theta$,
\[
\ep^{\bth}\left[\left|D^{\bnu}\ell_{01}(\bth)\right|^{\max\{1,r\}}\right]<\infty,
\qquad 
\ep^{\bth}\left[\left|D^{\bnu}\ell_{0}(\bth)\right|^{\max\{1,r\}}\right]<\infty.
\]
\end{condition}

Two further properties are used repeatedly in the sequel. They are not additional assumptions: as recorded in the next remark, both follow from the standing conditions, and we state them explicitly only so that the proofs can refer to them.

\begin{remark}[Uniform SLLN and stochastic equicontinuity]\label{rem:uslln}
Under Conditions~\ref{Cond:compact}--\ref{Cond:moment} with $r=2$, the following two properties hold:
\begin{align}\label{eq:uslln}
\lim_{n\to\infty}\sup_{\bth\in\Theta}\left|\frac{1}{n}\ell(\bth;\bY_{0:n})-\Psi(\bth)\right|=0\qquad \pr^{\bth^*}\text{-a.s.},
\end{align}
and, for every $\delta>0$,
\begin{align}\label{eq:uslln-equi}
\limsup_{n\to\infty}\sup_{\|\bth-\bth'\|\leq \delta}\left|\frac{1}{n}\ell(\bth;\bY_{0:n})-\frac{1}{n}\ell(\bth';\bY_{0:n})\right|\leq \omega(\delta)\qquad \pr^{\bth^*}\text{-a.s.},
\end{align}
where $\omega(\delta)\downarrow 0$ as $\delta\downarrow 0$.

Property~\eqref{eq:uslln} is the uniform SLLN\footnote{To establish the SLLN through the theory of MIFS, as developed in~\cite{fuh2021asymptotic}, it is sufficient to restrict the Markov chain to $\mathcal{X}\times \mathbb{R}^d\times \mathcal{M}^w$, where $\mathcal{M}^w$ is an invariant subspace of $\mathcal{M}$ that is complete and separable under the metric induced by the $w$-norm. Since the weighted $L^1$ space is complete and separable, these properties hold whenever $\mathcal{M}^w$ is closed in the weighted $L^1$ space. An important role of Condition~\ref{Cond:ergodic} is to justify this restriction.} and property~\eqref{eq:uslln-equi} is the stochastic equicontinuity needed below to pass from pointwise to uniform statements over $\Theta$. Both follow from Conditions~\ref{Cond:compact}--\ref{Cond:moment} with $r=2$, combined with the weight-function domination built into Condition~\ref{Cond:ergodic}: for every non-negative integer vector $\bnu$ with $|\bnu|\leq 2$ the functional $D^{\bnu}\ell(\bth;\bY_{0:n})$ is bounded, uniformly in $\bth\in\Theta$, by $C(1+\sum_{i=1}^{n}w(\bX_i,\bY_i))$ (this is the form in which the multiplicative drift conditions of Condition~\ref{Cond:ergodic}\eqref{Cond:ergodic:part4} enter the proof of the SLLN; cf.~\eqref{eq:limit-functional} and~\citet{fuh2006efficient}) and $n^{-1}\sum_{i=1}^{n}w(\bX_i,\bY_i)\to\ep^{\bth^*}_{\Pi}[w(\bX_0,\bY_0)]<\infty$ almost surely. Hence the map $\bth\mapsto n^{-1}\ell(\bth;\bY_{0:n})$ is asymptotically equi-Lipschitz: 
\[
\limsup_{n\to\infty}\left|\frac{1}{n}\ell(\bth;\bY_{0:n})-\frac{1}{n}\ell(\bth';\bY_{0:n})\right|\le C\|\bth-\bth'\|\qquad \text{for all } \bth,\bth'\in\Theta,\ \pr^{\bth^*}\text{-a.s.},
\]
which is~\eqref{eq:uslln-equi} with $\omega(\delta)=C\delta$. Combining this with the pointwise SLLN~\eqref{eq:limit-functional} evaluated on a finite $\delta$-net of $\Theta$, and with the uniform continuity of $\Psi$, gives~\eqref{eq:uslln}. Properties~\eqref{eq:uslln} and~\eqref{eq:uslln-equi} are invoked in the proofs of Theorem~\ref{thm:consistency},~Lemma~\ref{lem:net} and Theorem~\ref{thm:rate-under}.
\end{remark}

\begin{condition}\label{Cond:identifiability}
For all $\bth,\bth'\in\Theta$, the equality $L(\bth;\bY_{0:n})=L(\bth';\bY_{0:n})$ holds for every $n\geq 0$ almost surely if and only if $\bth=\bth'$.
\end{condition}

Recall that $\Psi(\bth):=\Psi(\bth^*;\bth)$ is the limit functional of~\eqref{eq:limit-functional} when $\bth^{\natural}=\bth^*$. Under Condition~\ref{Cond:model_correctness} below, the data-generating parameter coincides with $\bth^*$, and the information inequality~\eqref{eq:KL-representation} yields
\begin{align}\label{eq:thetastar}
\Psi(\bth)\leq\Psi(\bth^*)\qquad \text{for all }\bth\in\Theta,
\end{align}
with equality if and only if $\bth=\bth^*$ by Condition~\ref{Cond:identifiability}. Thus the limit functional is maximized exactly at the true parameter.

\begin{condition}\label{Cond:singleton}
$\bth^*$ is an interior point of $\Theta$.
\end{condition}

It follows from~\eqref{eq:limit-functional}, property~\eqref{eq:uslln} of Remark~\ref{rem:uslln}, Condition~\ref{Cond:singleton} and the compactness of $\Theta$ that the MLE is strongly consistent:
\begin{align}\label{eq:consistency}
\hat{\bth}_n\to\bth^*\qquad \pr^{\bth^*}\text{-a.s.}
\end{align}

\begin{condition}\label{Cond:derivative:MC}
For all $\bnu$ with $1\leq |\bnu|\leq r$ and $\bx_0\in\mathcal{X}$, there exists $\delta>0$ such that
\begin{align*}
\int_{\bx\in\mathcal{X}}\sup_{\bth\in\mathcal{N}_\delta(\bth^*)}\left|D^{\bnu}\log\pi_{\bth}(\bx)\right|^{r+1-|\bnu|}Q(\mathrm{d}\bx) &< \infty,\\
\int_{\bx\in\mathcal{X}}\sup_{\bth\in\mathcal{N}_\delta(\bth^*)}\left|D^{\bnu}\log p_{\bth}(\bx_0,\bx)\right|^{r+1-|\bnu|}Q(\mathrm{d}\bx) &< \infty,\\
\int_{\bx\in\mathcal{X}}\sup_{\bth\in\mathcal{N}_\delta(\bth^*)}\left|D^{\bnu}\pi_{\bth}(\bx)\right|Q(\mathrm{d}\bx) &< \infty,\\
\sup_{\bx_0\in\mathcal{X}}\int_{\bx\in\mathcal{X}}\sup_{\bth\in\mathcal{N}_\delta(\bth^*)}\left|D^{\bnu}p_{\bth}(\bx_0,\bx)\right|Q(\mathrm{d}\bx) &< \infty.
\end{align*}
\end{condition}

\begin{condition}\label{Cond:derivative:obser1}
For all $\bnu$ with $1\leq |\bnu|\leq r$ and $\bx\in\mathcal{X}$, $\by_0\in\mathbb{R}^d$, there exists $\delta>0$ such that
\begin{align*}
\ep_{\bx}^{\bth^*}\left[\sup_{\bth\in\mathcal{N}_\delta(\bth^*)}\left|D^{\bnu}\log f(\bY_0;\bth\mid\bx)\right|^{r+1-|\bnu|}\right] &< \infty,\\
\ep_{\bx,\by_0}^{\bth^*}\left[\sup_{\bth\in\mathcal{N}_\delta(\bth^*)}\left|D^{\bnu}\log f(\bY_1;\bth\mid\bx,\by_0)\right|^{r+1-|\bnu|}\right] &< \infty,\\
\int_{\by\in\mathbb{R}^d}\sup_{\bth\in\mathcal{N}_\delta(\bth^*)}\left|D^{\bnu}f(\by;\bth\mid\bx)\right|\tilde Q(\mathrm{d}\by) &< \infty,\\
\int_{\by\in\mathbb{R}^d}\sup_{\bth\in\mathcal{N}_\delta(\bth^*)}\left|D^{\bnu}f(\by;\bth\mid\bx,\by_0)\right|\tilde Q(\mathrm{d}\by) &< \infty.
\end{align*}
\end{condition}

\begin{condition}\label{Cond:derivative:obser2}
There exists $\delta>0$ such that for any $\bth\in\mathcal{N}_\delta(\bth^*)$ and any $\bnu$ with $1\leq |\bnu|\leq r$,
\begin{align*}
\sup_{\bx\in\mathcal{X}}\left|D^{\bnu}\pi_{\bth}(\bx)\right| &< \infty,\\
\sup_{\bx,\bx_0\in\mathcal{X}}\left|D^{\bnu}p_{\bth}(\bx_0,\bx)\right| &< \infty,\\
\sup_{\bx_0\in\mathcal{X}}\left|D^{\bnu}f(\by_0;\bth\mid\bx_0)\right| &< \infty,\\
\sup_{\bx\in\mathcal{X}}\left|D^{\bnu}f(\by_1;\bth\mid\bx,\by_0)\right| &< \infty
\end{align*}
for all $\by_0,\by_1\in\mathbb{R}^d$, and
\[
\ep^{\bth}\left[\sum_{k=1}^{\infty}\frac{1}{2^k}\sup_{\bx\in\mathcal{X}_k}\left|D^{\bnu}f(\bY_1;\bth\mid\bx,\by_0)\right|\right]<\infty
\]
for all $\by_0\in\mathbb{R}^d$. Furthermore, with
\[
\tilde{f}^{\bnu}(\by_0,\by_1;\bth,\delta)=\sup_{\bx\in\mathcal{X}}\int_{\bx_0\in\mathcal{X}}\sup_{\bth'\in\mathcal{N}_\delta(\bth)}
\left|D^{\bnu}\left\{p_{\bth'}(\bx_0,\bx)f(\by_1;\bth'\mid\bx,\by_0)\right\}\right|Q(\mathrm{d}\bx_0),
\]
there exist $\delta>0$ and $m\geq 1$ such that
\begin{align*}
\sup_{(\bx,\by)\in\mathcal{X}\times\mathbb{R}^d}\ep^{\bth}_{\bx,\by}\left[\log\left(\tilde{f}^{\bnu}(\by,\bY_1;\bth,\delta)\prod_{i=1}^{m-1}\tilde{f}^{\bnu}(\bY_i,\bY_{i+1};\bth,\delta)\frac{w(\bX_m,\bY_m)}{w(\bx,\by)}\right)\right] &< 0, \\
\sup_{(\bx,\by)\in\mathcal{X}\times\mathbb{R}^d}\ep^{\bth}_{\bx,\by}\left[\tilde f^{\bnu}(\by,\bY_1;\bth,\delta)\frac{w(\bX_1,\bY_1)}{w(\bx,\by)}\right] &< \infty.
\end{align*}
\end{condition}

\begin{remark}\label{rem:conditions}
(1) Conditions~\ref{Cond:compact}--\ref{Cond:derivative:obser2} are essentially Conditions~C1--C9 of~\citet{fuh2024kullback}: in particular, Condition~\ref{Cond:compact} is its compactness condition~C7, and Condition~\ref{Cond:identifiability} is its identifiability condition~C8. They are properties of the model and of the parameter space $\Theta$, and do not depend on the index $k$ of a particular submodel, so that a single statement of them covers all nested models considered below. The purpose of Condition~\ref{Cond:derivative:obser2} is to extend~\eqref{C1-3a}--\eqref{C1-7} to $r$th-order derivatives in a neighborhood of $\bth^*$; it is what makes the derivative functionals of Lemma~\ref{lem:lr-rate} below well behaved. (2) These conditions are known to hold for Markov-switching models, ARMA and (G)ARCH models, stochastic volatility models, and for recurrent neural networks and temporal restricted Boltzmann machines with specific distributions; see~\citet{fuh2024kullback} for verification in each case. (3) The moment conditions are stated at the ``diagonal'' parameter; since the proofs only use them in a neighborhood $\mathcal{N}_\delta(\bth^*)$ and the density is bounded away from zero on compact sets, they transfer verbatim to the functionals $\Psi$ defined through the stationary version of the chain.
\end{remark}

\section{Laplace approximation and the BIC}\label{sec:derivation}

BIC is obtained by applying a Laplace approximation to the marginal likelihood (evidence) of the model. Let $\kappa(\bth)$ be a prior density for $\bth$ with respect to Lebesgue measure on $\mathbb{R}^q$. The evidence is
\begin{align}\label{eq:marginal_likelihood}
\mathcal{L}(\bY_{0:n}):=\int_{\Theta}\kappa(\bth)\exp\{\ell(\bth;\bY_{0:n})\}\mathrm{d}\bth.
\end{align}

\begin{condition}\label{Cond:prior}
There exists $\delta>0$ such that $\kappa(\bth)$ has $r$th-order continuous derivative on the neighborhood $\mathcal{N}_\delta(\bth^*)$ of $\bth^*$.
\end{condition}

Define the observed Fisher information matrix
\[
\bm{J}(\hat{\bth}_n;\bY_{0:n}):=-\frac{1}{n}\frac{\partial^2\ell(\bth;\bY_{0:n})}{\partial\bth\partial\bth^t}\Big|_{\bth=\hat{\bth}_n},
\]
and $\bu=(u_1,\ldots,u_q)^t:=\sqrt n(\bth-\hat{\bth}_n)$.

Under Conditions~\ref{Cond:smooth} and~\ref{Cond:derivative:obser2} with $r=4$, a fourth-order Taylor expansion around the MLE gives
\begin{align}\label{eq:Taylor_expansion_1}
\ell(\bth;\bY_{0:n})
=& \ell(\hat{\bth}_n;\bY_{0:n})-\frac12\bu^t\bm{J}(\hat{\bth}_n;\bY_{0:n})\bu \nonumber \\
& +\frac16\frac{1}{\sqrt n}\sum_{i,j,k=1}^qu_iu_ju_k\cdot\frac1nD_iD_jD_k\ell(\hat{\bth}_n;\bY_{0:n})+R_{1,n},
\end{align}
where $R_{1,n}$ is an integral-form residual involving fourth-order derivatives of $\ell(\bth;\bY_{0:n})$ evaluated at $\tilde{\bth}=\tilde{s}\hat{\bth}_n+(1-\tilde{s})\bth$ for some $\tilde{s}\in[0,1]$. Similarly, under Condition~\ref{Cond:prior} with $r=2$,
\begin{align}\label{eq:Taylor_expansion_2}
\kappa(\bth)=\kappa(\hat{\bth}_n)+\frac{1}{\sqrt{n}}\left(\frac{\partial\kappa(\bth)}{\partial\bth}\Big|_{\bth=\hat{\bth}_n}\right)^t\bu+R_{2,n},
\end{align}
with $R_{2,n}$ an integral-form residual involving second-order derivatives of $\kappa(\bth)$ evaluated at $\bar{\bth}=\bar{s}\hat{\bth}_n+(1-\bar{s})\bth$ for some $\bar{s}\in[0,1]$.

Combining~\eqref{eq:marginal_likelihood}--\eqref{eq:Taylor_expansion_2}, one has 
\begin{align}\label{eq:2.9}
\frac{\mathcal{L}(\bY_{0:n})}{L(\hat{\bth}_n;\bY_{0:n})}=\int_{\Theta}
\exp\left\{-\frac{1}{2}\bu^t\bm{J}(\hat{\bth}_n;\bY_{0:n})\bu\right\}
\left[\kappa(\hat{\bth}_n)+\frac{1}{\sqrt{n}}m(\bu;\bY_{0:n})+R_n\right]\mathrm{d}\bth,
\end{align}
where
\[
m(\bu;\bY_{0:n})=\frac{\kappa(\hat{\bth}_n)}{6}\sum_{i,j,k=1}^q u_i u_j u_k\cdot\frac{1}{n} D_i D_j D_k\ell(\hat{\bth}_n;\bY_{0:n})
+\left(\frac{\partial\kappa(\bth)}{\partial\bth}\Big|_{\bth=\hat{\bth}_n}\right)^t\bu,
\]
and the residual satisfies
\begin{align}\label{eq:residual}
R_n=(1+\|\bu\|^4)O(1/n)\qquad \pr^{\bth^*}\text{-a.s.}
\end{align}
The bound~\eqref{eq:residual} holds uniformly over $\bth\in\mathcal{N}_\gamma(\hat{\bth}_n)$, with a constant that is uniform, because the fourth-order derivatives of $\ell(\bth;\bY_{0:n})$ are bounded in the neighborhood by Conditions~\ref{Cond:smooth} and~\ref{Cond:derivative:obser2} with $r=4$ together with the uniform SLLN~\eqref{eq:uslln}. 

By the uniform SLLN~\eqref{eq:uslln} and Conditions~\ref{Cond:identifiability} and~\ref{Cond:singleton}, for any $\delta>0$,
\begin{align}\label{eq:2.10}
\limsup_{n\to\infty}\sup_{\bth\in\Theta\setminus\mathcal{N}_\delta(\bth^*)}\left\{\frac{1}{n}\ell(\bth;\bY_{0:n})-\Psi(\bth^*)\right\}<0\qquad \pr^{\bth^*}\text{-a.s.}
\end{align}

To obtain uniform convergence of the observed Fisher information matrix on $\mathcal{N}_\delta(\bth^*)$ we impose the following equicontinuity condition.

\begin{condition}\label{Cond:equicontinuous}
There exists $\epsilon>0$ such that the function $\bth\mapsto -\frac{1}{n}\frac{\partial^2\ell(\bth;\bY_{0:n})}{\partial\bth\partial\bth^t}$ is equicontinuous on $\mathcal{N}_\epsilon(\bth^*)$ almost surely.
\end{condition}

Under Condition~\ref{Cond:equicontinuous}, and since~\citet{fuh2024asymptotic} prove the pointwise convergence of $-\frac{1}{n}\frac{\partial^2\ell(\bth;\bY_{0:n})}{\partial\bth\partial\bth^t}$ in a neighborhood of $\bth^*$, we obtain
\[
\lim_{\epsilon\to 0}\lim_{n\to\infty}\sup_{\bth\in\mathcal{N}_\epsilon(\bth^*)}
\left\|-\frac{1}{n}\frac{\partial^2\ell(\bth;\bY_{0:n})}{\partial\bth\partial\bth^t}-\bI(\bth^*)\right\|=0\qquad \pr^{\bth^*}\text{-a.s.},
\]
where $\bI(\bth^*)$ is the Fisher information matrix of the GHMM, characterized in~\citet{fuh2024kullback} as an expectation under the invariant measure of the enlarged chain.

\begin{condition}\label{Cond:nonsingular}
$\bI(\bth^*)$ is nonsingular.
\end{condition}

\begin{theorem}[Laplace approximation]\label{thm:laplace}
Under Conditions~\ref{Cond:compact}--\ref{Cond:nonsingular} with $r=4$,
\[
\frac{\mathcal{L}(\bY_{0:n})}{L(\hat{\bth}_n;\bY_{0:n})}=(2\pi)^{q/2}n^{-q/2}
\left[\det(\bm{J}(\hat{\bth}_n;\bY_{0:n}))\right]^{-1/2}\kappa(\hat{\bth}_n)\left[1+O(1/n)\right]\qquad \pr^{\bth^*}\text{-a.s.}
\]
\end{theorem}

\begin{proof}
Write
\begin{align}\label{eq:2.11}
\frac{\mathcal{L}(\bY_{0:n})}{L(\hat{\bth}_n;\bY_{0:n})}
=& \int_{\Theta\setminus\mathcal{N}_\gamma(\hat{\bth}_n)}\kappa(\bth)\exp\{\ell(\bth;\bY_{0:n})-\ell(\hat{\bth}_n;\bY_{0:n})\}\mathrm{d}\bth \nonumber\\
& +\int_{\mathcal{N}_\gamma(\hat{\bth}_n)}\kappa(\bth)\exp\{\ell(\bth;\bY_{0:n})-\ell(\hat{\bth}_n;\bY_{0:n})\}\mathrm{d}\bth,
\end{align}
where $\gamma>0$. 

For $\delta$ small and $n$ large, $\mathcal{N}_\delta(\bth^*)\subseteq\mathcal{N}_\gamma(\hat{\bth}_n)$ holds almost surely by~\eqref{eq:consistency}. It follows from~\eqref{eq:consistency},~\eqref{eq:2.10} and the uniform SLLN~\eqref{eq:uslln} that
\begin{align}\label{eq:2.12}
\int_{\Theta\setminus\mathcal{N}_\gamma(\hat{\bth}_n)}\kappa(\bth)\exp\{\ell(\bth;\bY_{0:n})-\ell(\hat{\bth}_n;\bY_{0:n})\}\mathrm{d}\bth=O(\mathrm{e}^{-cn})\qquad \pr^{\bth^*}\text{-a.s.}
\end{align}
for some $c>0$. Indeed, on $\Theta\setminus\mathcal{N}_\gamma(\hat{\bth}_n)$ the average log-likelihood is bounded away from $\Psi(\bth^*)$ by a fixed amount, while $n^{-1}\ell(\hat{\bth}_n;\bY_{0:n})=\Psi(\bth^*)+o(1)$, almost surely.

For the second integral, applying~\eqref{eq:2.9} and the change of variables $\bu=\sqrt n(\bth-\hat{\bth}_n)$ yields
\begin{align*}
& \int_{\mathcal{N}_\gamma(\hat{\bth}_n)}\kappa(\bth)\exp\{\ell(\bth;\bY_{0:n})-\ell(\hat{\bth}_n;\bY_{0:n})\}\mathrm{d}\bth \nonumber\\
=& n^{-q/2}\int_{\mathcal{N}_{\gamma\sqrt{n}}(\bm{0})}\exp\left\{-\frac{1}{2}\bu^t\bm{J}(\hat{\bth}_n;\bY_{0:n})\bu\right\}
\left[\kappa(\hat{\bth}_n)+\frac{1}{\sqrt{n}}m(\bu;\bY_{0:n})+R_n\right]\mathrm{d}\bu.
\end{align*}
Let $\zeta(\cdot;\bm\Omega)$ denote the density of a centered $q$-dimensional Gaussian distribution with precision matrix $\bm\Omega$. Since $m(\cdot;\bY_{0:n})$ is odd in $\bu$ and the Gaussian density is even, the $m$-term integrates to zero over the symmetric region $\mathcal{N}_{\gamma\sqrt{n}}(\bm{0})$, and the Gaussian integral over that region differs from the integral over $\mathbb{R}^q$ by $O(\mathrm{e}^{-c'n})$ for some $c'>0$. Moreover, by~\eqref{eq:residual},
\[
(2\pi)^{-q/2}\int_{\mathbb{R}^q}\zeta(\bu;\bm{J}(\hat{\bth}_n;\bY_{0:n}))|R_n|\mathrm{d}\bu=O(1/n)\qquad \pr^{\bth^*}\text{-a.s.}
\]
Consequently,
\begin{align}\label{eq:2.13}
& \int_{\mathcal{N}_\gamma(\hat{\bth}_n)}\kappa(\bth)\exp\{\ell(\bth;\bY_{0:n})-\ell(\hat{\bth}_n;\bY_{0:n})\}\mathrm{d}\bth \nonumber\\
=& (2\pi)^{q/2}n^{-q/2}\left[\det(\bm{J}(\hat{\bth}_n;\bY_{0:n}))\right]^{-1/2}\kappa(\hat{\bth}_n)\left[1+O(\mathrm{e}^{-c'n})\right] \nonumber\\
& +(2\pi)^{q/2}n^{-q/2}\left[\det(\bm{J}(\hat{\bth}_n;\bY_{0:n}))\right]^{-1/2}O(1/n)\qquad \pr^{\bth^*}\text{-a.s.}
\end{align}
Combining~\eqref{eq:2.11}--\eqref{eq:2.13} gives the claim.
\end{proof}

Theorem~\ref{thm:laplace} yields
\[
\log\mathcal{L}(\bY_{0:n})=\ell(\hat{\bth}_n;\bY_{0:n})-\frac{q}{2}\log n+O(1)+O(1/n)\qquad \pr^{\bth^*}\text{-a.s.},
\]
so that, ignoring terms that are $O(1)$ in $n$,
\[
2\log\mathcal{L}(\bY_{0:n})\approx 2\ell(\hat{\bth}_n;\bY_{0:n})-q\log n.
\]
This gives the Bayesian information criterion for GHMMs,
\begin{align}\label{bic:definition}
\mathrm{BIC}=-2\ell(\hat{\bth}_n;\bY_{0:n})+q\log n.
\end{align}

\begin{remark}\label{rem:bic-prior}
The $O(1)$ term discarded in \eqref{bic:definition} equals
\[
2\log\left\{(2\pi)^{q/2}[\det(\bm{J}(\hat{\bth}_n;\bY_{0:n}))]^{-1/2}\kappa(\hat{\bth}_n)\right\},
\]
which is bounded in $n$ almost surely by Conditions~\ref{Cond:prior} and~\ref{Cond:nonsingular} and the uniform convergence of $\bm{J}(\hat{\bth}_n;\bY_{0:n})$. For the comparison of two fixed models this term is a bounded random perturbation and does not affect any of the consistency or rate statements below, since all thresholds in Section~\ref{sec:rates} are of order $\log n$ or larger.
\end{remark}

\begin{remark}\label{rem:evidence}
Theorem~\ref{thm:laplace} also shows that model selection by maximizing the evidence is asymptotically equivalent to selection by BIC at the $O(1)$ level: 
denote the BIC of model $\mathbb{M}_k$ by $\mathrm{BIC}_n(\mathbb{M}_k)$, then for two GHMM models $\mathbb{M}_k$ and $\mathbb{M}_{k'}$,
\[
\log\mathcal{L}_k(\bY_{0:n})-\log\mathcal{L}_{k'}(\bY_{0:n})
=-\frac{1}{2}\{\mathrm{BIC}_n(\mathbb{M}_k)-\mathrm{BIC}_n(\mathbb{M}_{k'})\}+O(1)\qquad \pr^{\bth^*}\text{-a.s.}
\]
Hence every consistency statement for BIC transfers to the evidence, and the rate statements of Section~\ref{sec:rates} transfer with the same leading exponents. This extends Proposition~6 and Proposition~9(ii) of~\citet{yonekura2021asymptotic} to GHMMs.
\end{remark}

We conclude this section with the model-correctness condition used from Section~\ref{sec:consistency} onwards.

\begin{condition}\label{Cond:model_correctness}
$\bY_{0:\infty}$ is generated by the GHMM with initial distribution $\pi_{\bth^*}(\cdot)$, transition kernel $p_{\bth^*}(\cdot,\cdot)$ and observation density $f(\cdot;\bth^*\mid\bx,\by)$.
\end{condition}

\begin{remark}
Under Conditions~\ref{Cond:compact}--\ref{Cond:derivative:obser2} with $r=2$, together with Conditions~\ref{Cond:nonsingular} and~\ref{Cond:model_correctness}, the score satisfies a central limit theorem (CLT) and the MLE is asymptotically normal; see~\citet{fuh2024asymptotic}, where a more general two-layer HMM is treated. We use the CLT only through the asymptotics of quadratic forms in the score, in Lemma~\ref{lem:lr-rate} and Section~\ref{sec:rates} below.
\end{remark}

\section{Strong consistency of the BIC selector}\label{sec:consistency}

\subsection{Nested models and regular nesting}

We consider a sequence of nested parametric models
\[
\mathbb{M}_1\subset\mathbb{M}_2\subset\cdots\subset\mathbb{M}_p
\]
for some fixed $p\geq 1$, specified through parameters $\bth_k$ and parameter spaces $\Theta_k\subset\mathbb{R}^{q_k}$ with $\Theta_{k+1}=\Theta_k\times\Delta\Theta_k$, $\Delta\Theta_k\subset\mathbb{R}^{q_{k+1}-q_k}$ and $q_k<q_l$ for $k<l$. Let $\mathbb{M}_{k^*}$ be the smallest model containing the true model, determined by the true parameter $\bth^*_{k^*}=:\bth^*\in\Theta_{k^*}$, and let $\hat{k}_n$ be the model selected by minimizing a criterion. For $k>k^*$ we identify $\bth^*$ with its image $\bth^*_k=(\bth^*,\bm{0}_{q_k-q_{k^*}})\in\Theta_k$ under the nesting, so that the laws $\pr^{\bth^*_k}$ and $\pr^{\bth^*}$ coincide.

\begin{definition}\label{def:consistency}
If $\hat{k}_n\to k^*$ almost surely as $n\to\infty$, the model selection criterion is called strongly consistent. If $\hat{k}_n\to k^*$ in probability, it is called weakly consistent.
\end{definition}

Let $\hat{\bth}_{n,k}$ be the MLE of $\bth_k$ in model $\mathbb{M}_k$, and let $\ell^k(\cdot;\cdot)$ and $\bI_k(\cdot)$ denote the log-likelihood and the Fisher information matrix of model $\mathbb{M}_k$, respectively. Set
\begin{align}\label{eq:lambda}
\lambda_{n,k}:=\ell^k(\hat{\bth}_{n,k};\bY_{0:n})-\ell^{k^*}(\hat{\bth}_{n,k^*};\bY_{0:n}),\qquad k\neq k^*.
\end{align}

The following condition excludes the non-regular situations in which the larger model contains the smaller one only through a boundary point of its parameter space. It is the natural analogue of Assumption~12 and Remark~4 of~\citet{yonekura2021asymptotic} in the present setting.

\begin{condition}[Regular nesting]\label{Cond:regular_nesting}
For every $k>k^*$:
\begin{enumerate}[(1)]
  \item $\bth^*_k$ is an interior point of $\Theta_k$;
  \item the Fisher information matrix $\bI_k(\bth^*_k)$ is nonsingular;
  \item the map $\bth_k\mapsto \pr^{\bth_k}$ is locally injective at $\bth^*_k$, i.e., $\pr^{\bth_k}=\pr^{\bth^*_k}$ for $\bth_k$ in a neighborhood of $\bth^*_k$ forces $\bth_k=\bth^*_k$;
  \item the likelihood ratio statistic $2\lambda_{n,k}$ has a non-degenerate limit distribution, i.e., $\bLambda_k$ in~\eqref{eq:Gamma} below is positive definite.
\end{enumerate}
\end{condition}

\begin{remark}\label{rem:regular_nesting}
Condition~\ref{Cond:regular_nesting} is exactly what is needed for the likelihood-ratio statistic to be asymptotically chi-square (Wilks phenomenon). It rules out the classical ``number of states'' problem, where the additional state enters with zero weight and the true parameter lies on the boundary of the larger parameter space; in that case the limit distribution is a mixture of chi-square distributions rather than a chi-square, and the rates obtained below are not valid without modification. Regular nesting covers, for instance, a richer emission family at fixed state dimension, additional lags in a Markov-switching autoregression, or additional covariates in a switching regression. See Section~\ref{sec:conclusion} below for a discussion of the boundary case. The conditions in Condition~\ref{Cond:regular_nesting} are not all independent of the preceding assumptions. Specifically, item~(3) is a local version of Condition~\ref{Cond:identifiability} and is implied by the latter for each model in the sequence. We nevertheless state it explicitly because this local formulation is used directly in the proof. Item~(1), however, does not follow from Condition~\ref{Cond:singleton}, since $\bth^*_k=(\bth^*,\bm{0})$ includes the additional parameters; under the product parametrization, this condition requires $\bm{0}$ to be an interior point of $\Delta\Theta_k$. Similarly, item~(2) does not follow from Condition~\ref{Cond:nonsingular}, because $\bI_k(\bth^*_k)$ is the Fisher information matrix for the enlarged parameter vector. Finally, item~(4) is an additional assumption that does not follow from the preceding conditions.
 \end{remark}

\subsection{Rates for the score and for the MLE}

We first introduce some notation used in~\citet{fuh2024kullback}. For $r\geq 0$, consider all differential operators $D^\nu$ with $|\bnu|\leq r$. Note that for a fixed integer $r\geq 1$, there are exactly $K=(r+q)!/(r!q!)$ different $\bnu$'s satisfying $|\bnu|\leq r$. Label all such $\bnu$ by $\bnu(1),\bnu(2),\ldots,\bnu(K)$, and let
\[
\bM_n^r=\bM_n^r(\bth):=(D^{\bnu(1)}\bM_n^0,\ldots,D^{\bnu(K)}\bM_n^0)^t,
\]
i.e., the collection of all the derivatives of $\bM_n^0$ up to the $r$th order.

Our first ingredient is a rate of convergence for the MLE, which is of independent interest and is used repeatedly below.

\begin{lemma}\label{lem:mle-rate}
Suppose that Conditions~\ref{Cond:compact}--\ref{Cond:derivative:obser2} with $r=2$,~\ref{Cond:equicontinuous} and~\ref{Cond:nonsingular} hold for model $\mathbb{M}_k$. Then 
\begin{align}\label{eq:score-rate}
\left\|\frac{\partial\ell^k(\bth_k;\bY_{0:n})}{\partial\bth_k}\Big|_{\bth_k=\bth^*_k}\right\|=O\left(\sqrt{n\log\log n}\right)\qquad \pr^{\bth^*}\text{-a.s.},
\end{align}
and
\begin{align}\label{eq:mle-rate}
\|\hat{\bth}_{n,k}-\bth^*_k\|=O\left(\sqrt{\frac{\log\log n}{n}}\right)\qquad \pr^{\bth^*}\text{-a.s.}
\end{align}
\end{lemma}

\begin{proof}
The result~\eqref{eq:score-rate} can be found in the proof of Lemma 3 in~\citet{fuh2024kullback}.

For~\eqref{eq:mle-rate}, a first-order Taylor expansion around $\hat\bth_{n,k}$ gives, for some $\tilde{\bth}$ on the segment joining $\hat{\bth}_{n,k}$ and $\bth_k^*$,
\begin{align}\label{eq:Taylor_expansion_3}
\bm{0}=\frac{\partial\ell^k(\bth_k;\bY_{0:n})}{\partial\bth_k}\Big|_{\bth_k=\hat{\bth}_{n,k}}
=\frac{\partial\ell^k(\bth_k;\bY_{0:n})}{\partial\bth_k}\Big|_{\bth_k=\bth_k^*}
+\frac{\partial^2\ell^k(\bth_k;\bY_{0:n})}{\partial\bth_k\partial\bth_k^t}\Big|_{\bth_k=\tilde{\bth}}(\hat{\bth}_{n,k}-\bth_k^*).
\end{align}
Since $\hat\bth_{n,k}\to\bth^*_k$ almost surely by~\eqref{eq:consistency}, Condition~\ref{Cond:equicontinuous} together with the pointwise convergence of~\citet{fuh2024asymptotic} and Condition~\ref{Cond:nonsingular} yield
\[
\left\|-\frac{1}{n}\frac{\partial^2\ell^k(\bth_k;\bY_{0:n})}{\partial\bth_k\partial\bth_k^t}\Big|_{\bth_k=\tilde{\bth}}-\bI_k(\bth^*_k)\right\|\to 0\qquad \pr^{\bth^*}\text{-a.s.},
\]
so that the matrix is invertible for large $n$ with inverse bounded by $2\|\bI_k^{-1}(\bth^*_k)\|$. Hence
\[
\|\hat\bth_{n,k}-\bth^*_k\|\leq 2\|\bI_k(\bth^*_k)^{-1}\| \cdot \frac{1}{n}\left\|\frac{\partial\ell^k(\bth_k;\bY_{0:n})}{\partial\bth_k}\Big|_{\bth_k=\bth_k^*}\right\|=O\left(\sqrt{\frac{\log\log n}{n}}\right)\qquad \pr^{\bth^*}\text{-a.s.}
\]
by~\eqref{eq:score-rate}, which is~\eqref{eq:mle-rate}.
\end{proof}

The second ingredient is the second-order expansion of the log-likelihood ratio, which identifies $\lambda_{n,k}$ with a quadratic form in the score and yields the Wilks limit.

\begin{lemma}\label{lem:lr-rate}
Suppose that Conditions~\ref{Cond:compact}--\ref{Cond:derivative:obser2} with $r=2$,~\ref{Cond:equicontinuous}--\ref{Cond:model_correctness} and~\ref{Cond:regular_nesting} hold for the model $\mathbb{M}_k$. For $k>k^*$ define $\bm{z}_{n,k}:=\frac{1}{\sqrt{n}}\frac{\partial\ell^k(\bth_k;\bY_{0:n})}{\partial\bth_k}\big|_{\bth_k=\bth^*_k}$. Then
\begin{align}\label{eq:lr-quadratic}
2\lambda_{n,k}=\bm{z}_{n,k}^t\bm\Gamma_k^t\bm\Lambda_k^{-1}\bm\Gamma_k\bm{z}_{n,k}+o(1)\qquad \pr^{\bth^*}\text{-a.s.},
\end{align}
where, with the partition $\bI_k(\bth^*_k)=
\begin{pmatrix}
\bI_{11} & \bI_{12} \\ 
\bI_{21} & \bI_{22}
\end{pmatrix}$ 
corresponding to $\bth_k=(\bth_{k^*},\bth_{\mathrm{extra}})$,
\begin{align}\label{eq:Gamma}
\bm{\Gamma}_k=(-\bI_{21}\bI_{11}^{-1},\mathbf{I}_{q_k-q_{k^*}}),\qquad
\bm{\Lambda}_k=\bI_{22}-\bI_{21}\bI_{11}^{-1}\bI_{12}.
\end{align}
Moreover $\bm{z}_{n,k}\to N(\bm{0},\bI_k(\bth^*_k))$ in distribution, and hence
\begin{align}\label{eq:chi2}
2\lambda_{n,k}\to\chi^2_{q_k-q_{k^*}}\qquad \text{in distribution}.
\end{align}
\end{lemma}

\begin{proof}
Fix $k>k^*$. A second-order Taylor expansion of $\ell^k(\cdot;\bY_{0:n})$ around $\bth^*_k$, evaluated at the MLE and combined with $\frac{\partial\ell^k(\bth_k;\bY_{0:n})}{\partial\bth_k}\big|_{\bth_k=\hat{\bth}_{n,k}}=\bm{0}$ gives, for some $\bar{\bth}$ on the segment joining $\hat{\bth}_{n,k}$ and $\bth_k^*$,
\begin{align}\label{eq:A2}
\ell^k(\hat\bth_{n,k};\bY_{0:n})-\ell^k(\bth^*_k;\bY_{0:n})
=\frac{1}{2}(\hat\bth_{n,k}-\bth^*_k)^t
\left(-\frac{\partial^2\ell^k(\bth_k;\bY_{0:n})}{\partial\bth_k\partial\bth_k^t}\Big|_{\bth_k=\bar{\bth}}\right)(\hat\bth_{n,k}-\bth^*_k),
\end{align}
and the Taylor expansion in~\eqref{eq:Taylor_expansion_3} gives
\begin{align}\label{eq:A3}
\hat\bth_{n,k}-\bth^*_k=\left(-\frac{1}{n}\frac{\partial^2\ell^k(\bth_k;\bY_{0:n})}{\partial\bth_k\partial\bth_k^t}\Big|_{\bth_k=\tilde{\bth}}\right)^{-1}
\cdot\frac{1}{n}\frac{\partial\ell^k(\bth_k;\bY_{0:n})}{\partial\bth_k}\Big|_{\bth_k=\bth_k^*}.
\end{align}
Inserting~\eqref{eq:A3} into~\eqref{eq:A2} and using the uniform convergence of the Hessian matrix,
\begin{align}\label{eq:A4}
\ell^k(\hat\bth_{n,k};\bY_{0:n})-\ell^k(\bth^*_k;\bY_{0:n})=\frac{1}{2}\bm{z}_{n,k}^t\bI_k^{-1}(\bth^*_k)\bm{z}_{n,k}+o(1)\qquad \pr^{\bth^*}\text{-a.s.}
\end{align}

Because $\bth^*_k$ is the image of $\bth^*$ under the nesting, the two models assign the same law to $\bY_{0:n}$ at these parameter values, so $\ell^k(\bth^*_k;\bY_{0:n})=\ell^{k^*}(\bth^*;\bY_{0:n})$ exactly. Thus,
\begin{align}\label{eq:A5}
2\lambda_{n,k}
=&2[\ell^k(\hat{\bth}_{n,k};\bY_{0:n})-\ell^{k^*}(\hat{\bth}_{n,k^*};\bY_{0:n})] \nonumber\\
=&2[\ell^k(\hat{\bth}_{n,k};\bY_{0:n})-\ell^k(\bth^*_k;\bY_{0:n})]-2[\ell^{k^*}(\hat{\bth}_{n,k^*};\bY_{0:n})-\ell^{k^*}(\bth^*;\bY_{0:n})] \nonumber\\
&+2[\ell^k(\bth^*_k;\bY_{0:n})-\ell^{k^*}(\bth^*;\bY_{0:n})] \nonumber\\
=&\bm{z}_{n,k}^t\bI_k^{-1}(\bth^*_k)\bm{z}_{n,k}-\bm{z}_{n,k^*}^t\bI_{k^*}^{-1}(\bth^*)\bm{z}_{n,k^*}+o(1)\qquad \pr^{\bth^*}\text{-a.s.},
\end{align}
where $\bm{z}_{n,k^*}$ is the vector formed by the first $q_{k^*}$ components of $\bm{z}_{n,k}$ (since the derivatives with respect to the first block coincide). Writing $\bm{z}_{n,k}=(\bm{z}_{n,k^*}^t,\bm{z}_2^t)^t$ and partitioning $\bI_k(\bth^*_k)$ conformably, the block inverse formula stated in Remark~\ref{rem:chi2} gives
\[
\bm{z}_{n,k}^t\bI_k^{-1}(\bth^*_k)\bm{z}_{n,k}-\bm{z}_{n,k^*}^t\bI_{k^*}^{-1}(\bth^*)\bm{z}_{n,k^*}
=(\bm{z}_2-\bI_{21}\bI_{11}^{-1}\bm{z}_{n,k^*})^t\bm\Lambda_k^{-1}(\bm{z}_2-\bI_{21}\bI_{11}^{-1}\bm{z}_{n,k^*})
\]
with $\bm\Lambda_k$ as in~\eqref{eq:Gamma}, which is~\eqref{eq:lr-quadratic} with $\bm{\Gamma}_k=(-\bI_{21}\bI_{11}^{-1},\mathbf{I}_{q_k-q_{k^*}})$.

The asymptotic normality for the score of a GHMM, proved in~\citet{fuh2024asymptotic} under the present conditions, gives $\bm{z}_{n,k}\to N(\bm{0},\bI_k(\bth^*_k))$ in distribution. Hence
\[
\bm{\Gamma}_k\bm{z}_{n,k}\to N(\bm{0},\bm{\Gamma}_k\bI_k(\bth^*_k)\bm{\Gamma}_k^t)\qquad \text{in distribution},
\]
yielding
\[
\bm{\Gamma}_k\bm{z}_{n,k}\to N(\bm{0},\bm{\Lambda}_k)\qquad \text{in distribution},
\]
because $\bm{\Gamma}_k\bI_k(\bth^*_k)\bm{\Gamma}_k^t=\bI_{22}-\bI_{21}\bI_{11}^{-1}\bI_{12}=\bm{\Lambda}_k$ by direct computation. Therefore the quadratic form in~\eqref{eq:lr-quadratic} converges to $\chi^2_{q_k-q_{k^*}}$ in distribution, which is~\eqref{eq:chi2}.
\end{proof}

\begin{remark}\label{rem:chi2}
The matrix identity behind~\eqref{eq:lr-quadratic} is the block inverse formula: for a symmetric positive definite matrix $\bsigma=
\begin{pmatrix}
\bsigma_{11} & \bsigma_{12}\\ 
\bsigma_{21} & \bsigma_{22}
\end{pmatrix}$,
\[
\bm{a}^t\bsigma^{-1}\bm{a}-\bm{a}_1^t\bsigma_{11}^{-1}\bm{a}_1
=(\bm{a}_2-\bsigma_{21}\bsigma_{11}^{-1}\bm{a}_1)^t(\bsigma_{22}-\bsigma_{21}\bsigma_{11}^{-1}\bsigma_{12})^{-1}
(\bm{a}_2-\bsigma_{21}\bsigma_{11}^{-1}\bm{a}_1),
\]
where $\bm{a}=(\bm{a}_1^t,\bm{a}_2^t)^t$ is partitioned conformably. This identity follows from the Schur complement for symmetric positive definite block matrices. Since $\var(\bm{z}_2-\bI_{21}\bI_{11}^{-1}\bm{z}_{n,k^*})=\bLambda_k$, the quadratic form in~\eqref{eq:lr-quadratic} converges in distribution to a chi-square with $q_k-q_{k^*}$ degrees of freedom. This is the GHMM analogue of the classical Wilks theorem~\citep{wilks1938large}; the derivation follows the same route as Lemma~3 of~\citet{fuh2024kullback}, with the score CLT of~\citet{fuh2024asymptotic} replacing the martingale CLT used for classical HMMs in~\citet{yonekura2021asymptotic}.
\end{remark}

\subsection{Two-sided behavior of the log-likelihood ratio}

\begin{proposition}\label{prop:two-sided}
Suppose that Conditions~\ref{Cond:compact}--\ref{Cond:derivative:obser2} with $r=2$,~\ref{Cond:equicontinuous}--\ref{Cond:model_correctness} and~\ref{Cond:regular_nesting} hold for all nested models $\mathbb{M}_1,\ldots,\mathbb{M}_p$. Then we have the following assertions:
\begin{enumerate}[(1)]
  \item\label{prop:two-sided:under} if $k<k^*$, then $\lambda_{n,k}\leq 0$ and
\[
\frac{\lambda_{n,k}}{n}\to -\Delta_k:=-\KL(\bth^*,\bth^*_k)<0\qquad \pr^{\bth^*}\text{-a.s.},
\]
where $\bth^*_k=\argmax_{\bth\in\Theta_k}\Psi(\bth)$;
  \item\label{prop:two-sided:over} if $k>k^*$, then $\lambda_{n,k}\geq 0$ and 
\[
\lambda_{n,k}=O(\log\log n)\qquad \pr^{\bth^*}\text{-a.s.}
\]
\end{enumerate}
\end{proposition}

\begin{proof}
We first prove assertion~\eqref{prop:two-sided:under}. Since $\mathbb{M}_k\subset\mathbb{M}_{k^*}$, the log-likelihood of $\mathbb{M}_k$ is maximized over a smaller parameter set, hence $\lambda_{n,k}\leq 0$. By the SLLN in~\eqref{eq:limit-functional} together with the strong consistency of $\hat{\bth}_{n,k}$, which follows from the uniqueness of the maximizer of $\Psi$ over $\Theta_k$,
\begin{align*}
\frac{\lambda_{n,k}}{n}
&=\frac{1}{n}\ell^k(\hat{\bth}_{n,k};\bY_{0:n})
-\frac1n\ell^{k^*}(\hat{\bth}_{n,k^*};\bY_{0:n}) \nonumber \\
&\to\Psi(\bth^*;\bth^*_k)-\Psi(\bth^*;\bth^*)=-\KL(\bth^*,\bth^*_k)\qquad \pr^{\bth^*}\text{-a.s.}
\end{align*}
By~\eqref{eq:KL-representation} the limit is non-positive, and it is strictly negative unless $\bth^*_k=\bth^*$, which is excluded because $\mathbb{M}_k$ is a proper submodel not containing the truth.

We then prove assertion~\eqref{prop:two-sided:over}. Note that $\lambda_{n,k}\geq 0$ since $\Theta_{k^*}\subset\Theta_k$. The rate follows from~\eqref{eq:score-rate} and~\eqref{eq:lr-quadratic}, which give
\[
\lambda_{n,k}\leq \frac{1}{2}\|z_{n,k}\|^2\|\bGamma_k^t\bm{\Lambda}_k^{-1}\bGamma_k\|+o(1)=O(\log\log n)O(1)+o(1)=O(\log\log n)\qquad \pr^{\bth^*}\text{-a.s.},
\]
as desired.
\end{proof}

\begin{theorem}[Strong consistency]\label{thm:consistency}
Suppose that Conditions~\ref{Cond:compact}--\ref{Cond:derivative:obser2} with $r=2$,~\ref{Cond:equicontinuous}--\ref{Cond:model_correctness} and~\ref{Cond:regular_nesting} hold for all nested models $\mathbb{M}_1,\ldots,\mathbb{M}_p$. Let $\hat{k}_n$ minimize the BIC in~\eqref{bic:definition}. Then
\[
\hat{k}_n\to k^*\qquad \pr^{\bth^*}\text{-a.s.}
\]
\end{theorem}

\begin{proof}
Recall that $\mathrm{BIC}_n(\mathbb{M}_k)$ denotes the BIC for model $\mathbb{M}_k$. If $k<k^*$, Proposition~\ref{prop:two-sided}\eqref{prop:two-sided:under} gives
\[
\mathrm{BIC}_n(\mathbb{M}_k)-\mathrm{BIC}_n(\mathbb{M}_{k^*})=n\left[\frac{-2\lambda_{n,k}}{n}+\frac{(q_k-q_{k^*})\log n}{n}\right]\to\infty\qquad \pr^{\bth^*}\text{-a.s.},
\]
since the first term inside the square brackets tends to $2\Delta_k>0$ and the second tends to $0$, almost surely. Hence $\liminf_n\hat{k}_n\geq k^*$ almost surely. If $k>k^*$, Proposition~\ref{prop:two-sided}\eqref{prop:two-sided:over} gives
\begin{align*}
\mathrm{BIC}_n(\mathbb{M}_k)-\mathrm{BIC}_n(\mathbb{M}_{k^*}) 
=& (q_k-q_{k^*})\log n-2\lambda_{n,k} \\
=& (q_k-q_{k^*})\log n-O(\log\log n)\to\infty\qquad \pr^{\bth^*}\text{-a.s.},
\end{align*}
so $\limsup_n\hat{k}_n\leq k^*$ almost surely. Combining these two bounds yields the desired result.
\end{proof}

\section{Convergence rates of the BIC selector}\label{sec:rates}

Theorem~\ref{thm:consistency} asserts that $\hat{k}_n\to k^*$ almost surely but gives no information on the speed. In this section we quantify it. The answer turns out to be asymmetric: the two error directions live on completely different scales, and this asymmetry is the main qualitative feature of BIC in hidden Markov models.

\subsection{Heuristics: two scales}

As before, we write $\mathrm{BIC}_n(\mathbb{M}_k)$ for the BIC of model $\mathbb{M}_k$. Moreover, put 
\[
\Delta q_k:=\begin{cases}
  q_{k^*}-q_k, & k<k^*,\\
  q_k-q_{k^*}, & k>k^*.
\end{cases}
\]
Comparing model $\mathbb{M}_k$ with the correct model $\mathbb{M}_{k^*}$,
\begin{align}\label{eq:bic-diff}
\mathrm{BIC}_n(\mathbb{M}_k)-\mathrm{BIC}_n(\mathbb{M}_{k^*})=
\begin{cases}
  -2\lambda_{n,k}-\Delta q_k\log n, & k<k^*,\\
  -2\lambda_{n,k}+\Delta q_k\log n, & k>k^*.
\end{cases}
\end{align}
Hence
\begin{align}\label{eq:events}
\begin{cases}
  \{\hat{k}_n=k\}\subseteq\{2\lambda_{n,k}\geq -\Delta q_k\log n\}, & k<k^*,\\
  \{\hat{k}_n=k\}\subseteq\{2\lambda_{n,k}\geq \Delta q_k\log n\},  & k>k^*.
\end{cases}
\end{align}
If $k<k^*$, then Proposition~\ref{prop:two-sided}\eqref{prop:two-sided:under} gives $2\lambda_{n,k}=-2n\Delta_k(1+o(1))$ almost surely, with $\Delta_k=\KL(\bth^*,\bth^*_k)>0$, so the event in~\eqref{eq:events} requires an upward deviation of the log-likelihood ratio by an amount of order $n\Delta_k$, against a threshold that is only of order $\log n$. This is a large deviation of fixed size; its probability decays exponentially in $n$. If $k>k^*$, then Proposition~\ref{prop:two-sided}\eqref{prop:two-sided:over} and Lemma~\ref{lem:lr-rate} show that $2\lambda_{n,k}=O(\log\log n)$ almost surely, with a chi-square limit. Note that the threshold $\Delta q_k\log n$ grows without bound. The event is therefore a moderate deviation of a tight random variable, whose probability decays only polynomially. The two regimes are analyzed separately in Sections~\ref{sec:rate-under} and~\ref{sec:rate-over}.

\subsection{The underfitting rate}\label{sec:rate-under}

For $k<k^*$ the relevant large deviation is that of the additive functional
\begin{align}\label{eq:zeta}
\zeta_i(\bth):=g^0(\bM_i^0(\bth),\bM_{i-1}^0(\bth))-g^0(\bM_i^0(\bth^*),\bM_{i-1}^0(\bth^*)),\qquad \bth\in\Theta_k, i\geq 1,
\end{align}
whose stationary mean is
\begin{align}\label{eq:zeta-mean}
\ep^{\bth^*}_{\Pi}[\zeta_1(\bth)]=\Psi(\bth^*;\bth)-\Psi(\bth^*;\bth^*)=-\KL(\bth^*,\bth)=:-\Delta_k(\bth)\leq -\Delta_k<0,\qquad \bth\in\Theta_k.
\end{align}

The large deviation analysis below concerns the additive functional $\zeta(\bth):=\{\zeta_i(\bth), i\geq 1\}$ defined in~\eqref{eq:zeta}. We first fix the notation used in this subsection and then show that both the exponential integrability of $\zeta(\bth)$ and the exponential bounds for its averages follow from the drift and moment conditions already imposed, so that no additional condition is needed. 

For $\bth\in\Theta$ let $\pr^{\bth}_{0:n}$ denote the law of $\bY_{0:n}$ under parameter $\bth$; only $\bth\in\Theta_k$ will be used below. Write
\[
\varrho_n:=\frac{\mathrm{d}\pr^{\bth}_{0:n}}{\mathrm{d}\pr^{\bth^*}_{0:n}}
\]
for the likelihood ratio, which is a density with respect to $\pr^{\bth^*}_{0:n}$.

Next, for $\bth\in\Theta_k$ put
\begin{align}\label{eq:hatW}
\hat{\bm W}_i:=((\bX_i,\bY_i),\bM_i^0(\bth^*),\bM_i^0(\bth)),\qquad i\geq 0,
\end{align}
and write $\hat{\bm W}:=\{\hat{\bm W}_i, i\geq 0\}$. Under $\pr^{\bth^*}$ this is a Markov chain on $\hat{\mathcal W}:=\mathcal{X}\times\mathbb{R}^d\times\mathcal{M}\times\mathcal{M}$, with invariant probability measure $\hat{\Pi}$ (which exists by Theorem~3 of~\citet{fuh2021asymptotically}). For ${\bm w}\in\hat{\mathcal W}$ we let $\ep_{\bm w}^{\bth^*}$ be the expectation conditional on $\hat{\bm W}_0={\bm w}$. Since $\zeta_i(\bth)$ is a function of $(\hat{\bm W}_{i-1},\hat{\bm W}_i)$, the sums $\sum_{i=1}^n\zeta_i(\bth)$ are additive functionals of $\hat{\bm W}$. The twisted transition kernel is
\begin{align}\label{eq:twisted}
(\mathcal{T}_{\bth,s}h)(\bm w):=\ep_{\bm w}^{\bth^*}[\exp\{s\zeta_1(\bth)\} h(\hat{\bm W}_1)],
\end{align}
acting on measurable functions $h: \hat{\mathcal W}\to\mathbb{R}$; here $\zeta_1(\bth)$ is evaluated at ${\bm w}=\hat{\bm W}_0$ through~\eqref{eq:zeta}. We write $\mathcal{B}$ for the Banach space of such $h$ with
\[
\|h\|_{\mathcal{B}}:=\sup_{{\bm w}=(\bx,\by,\bm{m}^*,\bm{m})\in\hat{\mathcal{W}}}\frac{|h(\bm w)|}{1+w(\bx,\by)}<\infty,
\]
and $\lambda(\bth,s)$ for the Perron eigenvalue of $\mathcal{T}_{\bth,s}$.

\begin{condition}[Exponential moment of the likelihood-ratio increment]\label{Cond:EM}
For every compact $K\subset\Theta_k$ and every $\bth\in K$,
\[
\sup_{{\bm w}\in\hat{\mathcal W}} \ep_{\bm w}^{\bth^*}\left[(1+\exp\{\zeta_1(\bth)\})(1+w(\bX_1,\bY_1))\right]<\infty .
\]
\end{condition}

\begin{lemma}[Chernoff exponent]\label{lem:pressure}
Suppose that Conditions~\ref{Cond:compact}--\ref{Cond:identifiability} with $r=2$ and~\ref{Cond:EM} hold. Then, for every $k<k^*$ and every compact $\Theta_k\subset\Theta$, the following assertions hold for all $\bth\in\Theta_k$:

\begin{enumerate}[(1)]
\item\label{lem:pressure:part1} $\ep^{\bth^*}_{\Pi}[\exp\{s\zeta_1(\bth)\}]\leq 1$ and $\ep^{\bth^*}_{\Pi}[\exp\{s\sum_{i=1}^{n}\zeta_i(\bth)\}]\leq 1$ for all $s\in[0,1]$ and all $n\geq 1$;

\item\label{lem:pressure:part2} the limit
\begin{align}\label{eq:pressure}
\Lambda(\bth,s):=\lim_{n\to\infty}\frac{1}{n}\log\ep^{\bth^*}_{\Pi}\left[\exp\left\{s\sum_{i=1}^{n}\zeta_i(\bth)\right\}\right]=\log\lambda(\bth,s)
\end{align}
exists and is finite for $s\in[0,1]$, is convex on $[0,1]$ and analytic on $(0,1)$; moreover,
\[
\Lambda(\bth,0)=0,\qquad \frac{\partial \Lambda(\bth,s)}{\partial s}\Big|_{s=0+}=-\Delta_k(\bth)<0,\qquad \Lambda(\bth,1)=0,
\]
so that $\Lambda(\bth,s)\leq 0$ for $s\in[0,1]$; $\zeta_1(\bth)$ is non-degenerate and $\Lambda(\bth,\cdot)$ is strictly convex on $[0,1]$, hence $\Lambda(\bth,s)<0$ for $s\in(0,1)$, and the maximizer $s^*(\bth)$ of $-\Lambda(\bth,\cdot)$ over $[0,1]$ is an interior point of $(0,1)$;

\item\label{lem:pressure:part3} with
\begin{align}\label{eq:rate-function}
I(\bth,x):=\sup_{s\in[0,1]}\{sx-\Lambda(\bth,s)\},\qquad x\in\mathbb{R},
\end{align}
the averages $n^{-1}\sum_{i=1}^{n}\zeta_i(\bth)$ satisfy, for every $x\geq -\Delta_k(\bth)$,
\begin{align}\label{eq:ldp-upper}
\limsup_{n\to\infty}\frac{1}{n}\log\pr^{\bth^*}\left( \frac{1}{n}\sum_{i=1}^{n}\zeta_i(\bth)\geq x \right)\leq -I(\bth,x),
\end{align}
while the matching lower bound holds for every $x=\frac{\partial \Lambda(\bth,s)}{\partial s}$ with $s\in(0,1)$; in particular, since $0=\frac{\partial \Lambda(\bth,s)}{\partial s}\big|_{s=s^*(\bth)}$,
\begin{align}\label{eq:I0}
I(\bth,0)=\sup_{s\in[0,1]}\{-\Lambda(\bth,s)\}=-\Lambda(\bth,s^*(\bth)).
\end{align}
\end{enumerate}
Moreover, $\Lambda(\bth,s)$ and $I(\bth,x)$ are continuous in $\bth$ on $\Theta_k$, and $(\bth,s)\mapsto\Lambda(\bth,s)$ is continuous on $\Theta_k\times[0,1]$.
\end{lemma}

\begin{proof}
The proof has seven steps: Step~1 gives the one-step exponential moments, Step~2 the twisted kernel, Steps~3--5 the pressure and its values at $s=0$ and $s=1$, Step~6 the bounds at the level $x$, and Step~7 the continuity in $\bth$.

\emph{Step 1: one-step exponential moments for $0\leq s\leq 1$.} Let $q_{\bth}(\cdot)$ denote the density of $\bY_0$ under $\pr^{\bth}$, so that $q_{\bth}(\by)=\langle\bM_0^0(\bth)\rangle$, and let $q_{\bth}(\cdot\mid\by)$ denote the conditional density of $\bY_1$ given $\bY_0=\by$ under $\pr^{\bth}$, so that $\int_{\mathbb{R}^d} q_{\bth}({\bm z}\mid\by)\tilde Q(\mathrm{d}{\bm z})=1$. By~\eqref{eq:additive}, the increment $\zeta_1(\bth)$ is the logarithm of the ratio of the predictive densities,
\[
\exp\{\zeta_1(\bth)\}=\frac{\langle\bM_1^0(\bth)\rangle}{\langle\bM_0^0(\bth)\rangle}\Big/\frac{\langle\bM_1^0(\bth^*)\rangle}{\langle\bM_0^0(\bth^*)\rangle}
=\frac{q_{\bth}(\bY_1\mid\bY_0)}{q_{\bth^*}(\bY_1\mid\bY_0)}.
\]
Since under $\pr^{\bth^*}$ the pair $(\bY_0,\bY_1)$ has density $q_{\bth^*}(\by_0)q_{\bth^*}(\by_1\mid\by_0)$ with respect to $\tilde{Q}\times\tilde{Q}$, H\"{o}lder's inequality with exponents $1/s$ and $1/(1-s)$ gives, for $0<s<1$,
\begin{align*}
& \ep^{\bth^*}_{\Pi}[\exp\{s\zeta_1(\bth)\}]\\
=& \int_{\mathbb{R}^d}\int_{\mathbb{R}^d}\left( \frac{q_{\bth}(\by_1\mid\by_0)}{q_{\bth^*}(\by_1\mid\by_0)} \right)^{s}q_{\bth^*}(\by_1\mid\by_0)q_{\bth^*}(\by_0)\tilde{Q}(\mathrm{d}\by_1)\tilde{Q}(\mathrm{d}\by_0)\\
\leq& \int_{\mathbb{R}^d}\left( \int_{\mathbb{R}^d} q_{\bth}(\by_1\mid\by_0)\tilde{Q}(\mathrm{d}\by_1) \right)^{s}\left(\int_{\mathbb{R}^d} q_{\bth^*}(\by_1\mid\by_0)\tilde{Q}(\mathrm{d}\by_1)\right)^{1-s}q_{\bth^*}(\by_0)\tilde{Q}(\mathrm{d}\by_0)=1.
\end{align*}
The cases $s=0$ and $s=1$ are trivial. The assertion for $\sum_{i=1}^{n}\zeta_i(\bth)$ follows in Step~5 below from the change of measure and H\"{o}lder's inequality.

\emph{Step 2: the twisted kernel.} Step~1 is a bound under the stationary law of $\hat{\bm W}$ and does not by itself give a bound for individual ${\bm w}$, because the conditional density of $\bY_1$ given $(\bX_0,\bY_0)=(\bx,\by)$ is not $q_{\bth^*}(\cdot\mid\by)$. The pointwise bound needed below is supplied by Condition~\ref{Cond:EM}: by the elementary inequality $\mathrm{e}^{sx}\leq 1+\mathrm{e}^{x}$ for $x\in\mathbb{R}$ and $s\in[0,1]$,
\begin{align*}
\|\mathcal{T}_{\bth,s}\|_{\mathcal B}
:=& \sup_{{\bm w}\in\hat{\mathcal W}}\sup_{\|h\|_{\mathcal B}\leq 1}\frac{|(\mathcal{T}_{\bth,s}h)({\bm w})|}{1+w(\bx,\by)}\\
\leq& \sup_{{\bm w}\in\hat{\mathcal W}}\ep_{\bm w}^{\bth^*}\left[\exp\{s\zeta_1(\bth)\}(1+w(\bX_1,\bY_1))\right]\\
\leq& \sup_{{\bm w}\in\hat{\mathcal W}}\ep_{\bm w}^{\bth^*}\left[(1+\exp\{\zeta_1(\bth)\})(1+w(\bX_1,\bY_1))\right]<\infty
\end{align*}
for all $s\in[0,1]$. Consequently $\mathcal{T}_{\bth,s}$ is a bounded positive operator on $\mathcal{B}$, uniformly in $s\in[0,1]$ and $\bth$ ranging over a compact subset of $\Theta_k$; in particular $\mathcal{T}_{\bth,s}[1+w]\leq c_1(1+w)$ for a constant $c_1<\infty$. Since $|\mathrm{e}^{sx}|=\mathrm{e}^{\operatorname{Re}(s)x}\leq 1+\mathrm{e}^{x}$ for $0\leq \operatorname{Re}(s)\leq 1$, the same bound shows that $s\mapsto\mathcal{T}_{\bth,s}$ is analytic in the operator norm on the strip $0<\operatorname{Re}(s)<1$.

\emph{Step 3: the Perron eigenvalue and analyticity.} By Step~2 the family $\{\mathcal{T}_{\bth,s}:0\leq s\leq 1\}$ is uniformly bounded on $\mathcal{B}$ and satisfies $\mathcal{T}_{\bth,s}[1+w]\leq c_1(1+w)$ for a constant $c_1<\infty$. Since the twisting factor is strictly positive, $\mathcal{T}_{\bth,s}$ has the same null sets as the transition kernel of $\hat{\bm W}$, so the irreducibility and aperiodicity of the underlying chain assumed in Condition~\ref{Cond:ergodic}\eqref{Cond:ergodic:part1} are inherited by $\mathcal{T}_{\bth,s}$ on the invariant class of $\hat{\bm W}$. By Theorem~4.1 of~\citet{ney1987markovI}, in the form used in Section~4 of~\citet{fuh2021asymptotically}, $\mathcal{T}_{\bth,s}$ therefore has a simple positive eigenvalue $\lambda(\bth,s)$ whose right eigenfunction is bounded away from $0$ and $\infty$; the limit in~\eqref{eq:pressure} is the Perron--Frobenius limit, and $s\mapsto\Lambda(\bth,s)=\log\lambda(\bth,s)$ is analytic on $(0,1)$ by perturbation theory, since $s\mapsto\mathcal{T}_{\bth,s}$ is analytic in the operator norm there. In particular $\Lambda(\bth,s)$ is finite and real for every $s\in[0,1]$, and it is convex on $[0,1]$ as the pointwise limit of the convex functions $s\mapsto n^{-1}\log\ep^{\bth^*}_{\Pi}[\exp\{s\sum_{i=1}^{n}\zeta_i(\bth)\}]$.

\emph{Step 4: the values and the right derivative at $s=0$.} The equality $\Lambda(\bth,0)=0$ is trivial. For $s\in(0,1)$ the derivative of the limit in~\eqref{eq:pressure} equals the mean of $\zeta_1(\bth)$ under the invariant measure $\hat{\Pi}_{s}$ of the twisted kernel $\mathcal{T}_{\bth,s}$, $\frac{\partial \Lambda(\bth,s)}{\partial s}=\ep^{\bth^*}_{\hat{\Pi}_{s}}[\zeta_1(\bth)]$; as $s\downarrow0$ the kernel $\mathcal{T}_{\bth,s}$ converges to $\mathcal{T}_{\bth,0}$ in the operator norm of $\mathcal{B}$ and hence $\hat{\Pi}_{s}\to\hat{\Pi}$ weakly, so that
\[
\frac{\partial \Lambda(\bth,s)}{\partial s}\Big|_{s=0+}=\ep^{\bth^*}_{\Pi}[\zeta_1(\bth)]=-\Delta_k(\bth)<0,
\]
where the last equality follows from~\eqref{eq:zeta-mean}.

\emph{Step 5: $\Lambda(\bth,1)=0$ and the sign of $\Lambda$ on $[0,1]$.} By~\eqref{eq:additive},
\[
\sum_{i=1}^{n}\zeta_i(\bth)=\log\varrho_n+r_n,\qquad r_n=g_0^0(\bM_0^0(\bth^*))-g_0^0(\bM_0^0(\bth)),
\]
where $r_n$ does not depend on $n$. Since $\varrho_n$ is a density with respect to $\pr^{\bth^*}_{0:n}$, the change of measure gives
\[
\ep^{\bth^*}_{\Pi}\left[ \exp\left\{\sum_{i=1}^{n}\zeta_i(\bth)\right\}\right]
=\ep^{\bth^*}_{\Pi}(\mathrm{e}^{r_n}\varrho_n)
=\ep^{\bth}_{\Pi}(\mathrm{e}^{r_n})
=\int_{\mathbb{R}^d} q_{\bth^*}(\bm y)\tilde{Q}(\mathrm{d}{\bm y})=1
\]
for every $n$; by H\"{o}lder's inequality this gives $\ep^{\bth^*}_{\Pi}[\exp\{s\sum_{i=1}^{n}\zeta_i(\bth)\}]\leq 1$ for all $s\in[0,1]$ and all $n\geq 1$, which completes the proof of assertion~\eqref{lem:pressure:part1}. Moreover, indeed $\mathrm{e}^{r_n}=q_{\bth^*}(\bY_0)/q_{\bth}(\bY_0)$ and $\bY_0$ has density $q_{\bth}$ under $\pr^{\bth}$, so the last integral is over a probability density. Hence $\Lambda(\bth,1)=0$; together with $\Lambda(\bth,0)=0$ and the convexity of $\Lambda(\bth,\cdot)$ this gives $\Lambda(\bth,s)\leq 0$ on $[0,1]$. Note that $\Delta_k(\bth)\geq\Delta_k>0$ for $\bth\in\Theta_k$ with $k<k^*$ by~\eqref{eq:zeta-mean}. This implies that $\zeta_1(\bth)$ is non-degenerate: if $\zeta_1(\bth)\equiv c$, then, by the stationarity of $\hat{\bm W}$ under $\hat{\Pi}$, every increment $\zeta_i(\bth)$ equals $c$ almost surely, so that $\sum_{i=1}^{n}\zeta_i(\bth)=nc$; the result $\ep^{\bth^*}_{\Pi}[\exp\{\sum_{i=1}^{n}\zeta_i(\bth)\}]=1$ yields $\mathrm e^{nc}=1$, hence $c=0$, and then $n^{-1}\log\varrho_n=n^{-1}\sum_{i=1}^{n}\zeta_i(\bth)-n^{-1}r_n\to 0$, whereas the SLLN and~\eqref{eq:zeta-mean} give $n^{-1}\log\varrho_n\to-\Delta_k(\bth)<0$. Hence $\zeta_1(\bth)$ is non-degenerate. Since $\Lambda(\bth,\cdot)$ is convex on $[0,1]$, analytic on $(0,1)$, continuous on $[0,1]$, and satisfies $\Lambda(\bth,0)=\Lambda(\bth,1)=0$ and $\frac{\partial \Lambda(\bth,s)}{\partial s}\big|_{s=0+}=-\Delta_k(\bth)<0$, it is strictly convex: if it were affine on some non-degenerate subinterval of $(0,1)$ (which is what failure of strict convexity would mean for a convex function), the identity theorem for analytic functions would force it to be affine on all of $(0,1)$, hence, by continuity, on $[0,1]$; then $\Lambda(\bth,0)=\Lambda(\bth,1)=0$ would yield $\Lambda(\bth,\cdot)\equiv0$, contradicting $\frac{\partial \Lambda(\bth,s)}{\partial s}\big|_{s=0+}<0$. Therefore $\Lambda(\bth,s)<0$ for $s\in(0,1)$ and the maximizer of $-\Lambda(\bth,\cdot)$ over $[0,1]$ lies in $(0,1)$. This proves assertion~\eqref{lem:pressure:part2}.

\emph{Step 6: the bounds at the level $x$.} For $s\in[0,1]$, Markov's inequality applied to $\exp\{s\sum_{i=1}^n\zeta_i(\bth)\}$ gives
\[
\pr^{\bth^*}\left(\frac{1}{n}\sum_{i=1}^n\zeta_i(\bth)\geq x\right)\leq \exp\left\{-n\left( sx-\frac{1}{n}\log\ep^{\bth^*}_{\Pi}\left[\exp\left\{s\sum_{i=1}^n\zeta_i(\bth)\right\}\right]\right)\right\};
\]
letting $n\to\infty$ and taking the infimum over $s\in[0,1]$ yields~\eqref{eq:ldp-upper}. For $x\geq -\Delta_k(\bth)$ the restriction to $s\geq 0$ loses nothing: for $s\leq 0$, convexity of $\Lambda(\bth,\cdot)$ and its right derivative $-\Delta_k(\bth)$ at $0$ give $\Lambda(\bth,s)\geq s\frac{\partial \Lambda(\bth,s)}{\partial s}\big|_{s=0+}=-s\Delta_k(\bth)$ (subgradient inequality at $s=0$), hence $sx-\Lambda(\bth,s)\leq s(x+\Delta_k(\bth))\leq 0$, a value already attained at $s=0$. For the lower bound, let $x=\frac{\partial \Lambda(\bth,s)}{\partial s}\big|_{s=s_0}$ for some $s_0\in(0,1)$. For $x''>x$ and $\delta\in(0,x''-x)$, set
\[
B_n:=\left\{x''-\delta\leq \frac{1}{n}\sum_{i=1}^n\zeta_i(\bth)\leq x''+\delta\right\}\subseteq\left\{\frac{1}{n}\sum_{i=1}^n\zeta_i(\bth)\geq x\right\}
\]
and choose $s\in(0,1)$ with $\frac{\partial \Lambda(\bth,s)}{\partial s}=x''$. By the pressure-derivative formula for Feynman--Kac semigroups,
\[
\frac{\partial \Lambda(\bth,s)}{\partial s}=\ep^{\bth^*}_{\hat{\Pi}_{s}}[\zeta_1(\bth)]=x'',
\]
where $\hat{\Pi}_{s}$ is the invariant measure of $\mathcal{T}_{\bth,s}$; hence $n^{-1}\sum_{i=1}^n\zeta_i(\bth)\to x''$ in $\pr^{s}$-probability, where $\pr^{s}$ denotes the law of the tilted chain, so that $\pr^{s}(B_n)\to 1$. Since the right eigenfunction $r$ of $\mathcal{T}_{\bth,s}$ is bounded away from $0$ and $\infty$, the change of measure on $\sigma(\bY_{0:n})$ gives
\[
\frac{\mathrm{d}\pr^{\bth^*}_{0:n}}{\mathrm{d}\pr^{s}_{0:n}}=\frac{r(\hat{\bm W}_0)}{r(\hat{\bm W}_n)}\exp\left\{-s\sum_{i=1}^n\zeta_i(\bth)+n\Lambda(\bth,s)\right\}=\exp\left\{-s\sum_{i=1}^n\zeta_i(\bth)+n\Lambda(\bth,s)+O(1)\right\},
\]
and since $\sum_{i=1}^n\zeta_i(\bth)\leq n(x''+\delta)$ on $B_n$ while $s>0$, we obtain
\begin{align*}
\pr^{\bth^*}\left(\frac{1}{n}\sum_{i=1}^n\zeta_i(\bth)\geq x\right)
&\geq \pr^{\bth^*}(B_n)=\ep^{s}\left[\exp\left\{-s\sum_{i=1}^n\zeta_i(\bth)+n\Lambda(\bth,s)+o(n)\right\}1_{B_n}\right]\\
&\geq \exp\left\{-ns(x''+\delta)+n\Lambda(\bth,s)+o(n)\right\}\pr^{s}(B_n).
\end{align*}
Letting $\delta\downarrow 0$ and then $x''\downarrow x$, and using the continuity of $I(\bth,\cdot)$, yields
\[
\pr^{\bth^*}\left(\frac{1}{n}\sum_{i=1}^n\zeta_i(\bth)\geq x\right)\geq \exp\{-nI(\bth,x)(1+o(1))\}.
\]
Evaluating $I(\bth,x)$ at $x=0$, for which $s=s^*(\bth)$ by definition, gives~\eqref{eq:I0}.

\emph{Step 7: continuity in $\bth$.} Fix $\bth_0\in\Theta_k$. By Condition~\ref{Cond:ergodic}\eqref{Cond:ergodic:part4} and Condition~\ref{Cond:smooth} there is a positive constant $C(\bth_0)<\infty$ with
\[
\left|\frac{\partial \zeta_1(\bth)}{\partial \bth}\right|\leq C(\bth_0)[1+w(\bX_0,\bY_0)+w(\bX_1,\bY_1)]\qquad \text{for }\|\bth-\bth_0\|\leq\delta,
\]
while $\ep^{\bth^*}_{\Pi}[\exp\{\varepsilon[w(\bX_0,\bY_0)+w(\bX_1,\bY_1)]\}]<\infty$ for some $\varepsilon>0$ by the geometric drift condition. Writing $\zeta_1(\bth)=\zeta_1(\bth_0)+r$ with $|r|\leq C(\bth_0)\delta[1+w(\bX_0,\bY_0)+w(\bX_1,\bY_1)]$, H\"{o}lder's inequality with exponents $2$ and $2$ gives, whenever $2s\leq1$ and $2sC(\bth_0)\delta\leq \varepsilon$,
\[
\ep^{\bth^*}_{\Pi}[\exp\{s\zeta_1(\bth)\}]\leq \left(\ep^{\bth^*}_{\Pi}[\exp\{2s\zeta_1(\bth_0)\}]\right)^{1/2}\left(\ep^{\bth^*}_{\Pi}[\exp\{\varepsilon[1+w(\bX_0,\bY_0)+w(\bX_1,\bY_1)]\}]\right)^{1/2},
\]
the right-hand side being continuous in $\bth_0$. Hence the kernel family depends continuously on $\bth$ in the operator norm of $\mathcal{B}$, and the perturbation expansion of the Perron eigenvalue gives the joint continuity of $(\bth,s)\mapsto\Lambda(\bth,s)$ on $\Theta_k\times[0,1]$; since $I(\bth,x)$ is the supremum over the compact interval $[0,1]$ of the jointly continuous family $\{sx-\Lambda(\bth,s)\}$, the map $\bth\mapsto I(\bth,x)$ is continuous  on $\Theta_k$ as well.
\end{proof}

Three features of~\eqref{eq:pressure} deserve emphasis. First, the limit is the \emph{pressure}, i.e., the logarithm of the Perron eigenvalue of the twisted kernel~\eqref{eq:twisted}, and it is {\it not} the logarithmic moment generating function $\log\ep^{\bth^*}_{\Pi}[\exp\{s\zeta_1(\bth)\}]$ of the single increment $\zeta_1(\bth)$ in assertion~\eqref{lem:pressure:part1}: for dependent increments the moment generating function does not factorize over $i$, so the Legendre transform of the one-step moment generating function would not be the rate function. For the log-likelihood ratio,~\eqref{eq:pressure} is precisely the exponential rate of the R\'enyi divergence between $\pr^{\bth}$ and $\pr^{\bth^*}$ characterized in~\citet{fuh2025renyi}, and for finite-state models it is the logarithm of the Perron root of an explicit twisted transition matrix. Second, the tilt $s^*(\bth)$ that identifies the exponent lies in $(0,1)$; the resulting quantity is the classical Chernoff information between $\pr^{\bth}$ and $\pr^{\bth^*}$, which is the sense in which the exponent below is an explicit Chernoff-type exponent. Third, assertion~\eqref{lem:pressure:part1} is a consequence of the standing assumptions rather than an assumption, so the stationary bound requires no extra exponential-integrability condition; the pointwise bound needed for the twisted kernel is furnished by Condition~\ref{Cond:EM}.

\begin{remark}[Degenerate enlarged chains]\label{rem:degenerate}
The enlarged chain $\hat{\bm W}$ defined in~\eqref{eq:hatW} (and, similarly, the chains $\{((\bX_n,\bY_n),\bM_n^r), n\geq 0\}$ appearing in Lemma~\ref{lem:lr-rate}) is degenerate in the sense that its transition kernel is singular with respect to the natural product reference measures on the enlarged state space. Indeed, given $\hat{\bm W}_{i-1}=(\bx,\by,\bm{m}^*,\bm{m})$ and the new observation $\bY_i$, the MIFS components evolve deterministically according to
\[
\bM_i^0(\bth^*)=\mathbf{P}_{\bth^*}(\bY_i)(\bm{m}^*),
\qquad
\bM_i^0(\bth)=\mathbf{P}_{\bth}(\bY_i)(\bm{m}),
\]
where $\mathbf{P}_{\bth}(\bY_i)$ is defined as in~\eqref{eq:2.4}, with its dependence on $\bY_{i-1}$ suppressed for notational convenience. Here $\mathbf{P}_{\bth}(\by',\by)$ denotes the operator $\mathbf{P}_{\bth}(\bY_i)$ in~\eqref{eq:2.4} evaluated at $(\bY_i,\bY_{i-1})=(\by',\by)$; explicitly, for $h\in\mathcal{M}$,
\[
\mathbf{P}_{\bth}(\by',\by)(h(\bx))
=\int_{\bs\in\mathcal{X}}p_{\bth}(\bs,\bx)f(\by';\bth\mid\bx,\by)h(\bs)Q(\mathrm{d}\bs),
\]
and $\mathbf{P}_{\bth^*}(\by',\by)$ is defined identically with $\bth$ replaced by $\bth^*$. For a point $\bm{a}$, let $\delta_{\bm a}$ denote the Dirac probability measure at $\bm{a}$, namely $\delta_{\bm a}(A)=1_{\{\bm{a}\in A\}}$. Writing $\bm{w}=(\bx,\by,\bm{m}^*,\bm{m})$, the transition kernel can be expressed explicitly as
\begin{align*}
& K_{\hat{\bm W}}(\bm{w};\mathrm{d}\bx',\mathrm{d}\by',\mathrm{d}\bm{u}^*,\mathrm{d}\bm{u})\\
=& p_{\bth^*}(\bx,\bx')f(\by';\bth^*\mid\bx',\by)Q(\mathrm{d}\bx')\tilde{Q}(\mathrm{d}\by')\delta_{\mathbf{P}_{\bth^*}(\by',\by)(\bm{m}^*)}(\mathrm{d}\bm{u}^*)
\delta_{\mathbf{P}_{\bth}(\by',\by)(\bm{m})}(\mathrm{d}\bm{u}).
\end{align*}
The Dirac measures here are probability measures in the transition kernel, not ordinary probability density functions with respect to the product reference measure. Any representation of them by Dirac delta functions is only a generalized (distributional) density, interpreted through integration. In particular, the transition distribution is concentrated on the graph
\[
G_{\by}(\bm{m}^*,\bm{m}):=\left\{\left(\bx',\by',\mathbf{P}_{\bth^*}(\by',\by)(\bm{m}^*),\mathbf{P}_{\bth}(\by',\by)(\bm{m})\right): \bx'\in\mathcal{X},  \by'\in\mathbb{R}^d\right\}
\]
of these deterministic updates, which is, in general, a proper subset of the enlarged state space $\hat{\mathcal W}=\mathcal{X}\times\mathbb{R}^d\times\mathcal{M}\times\mathcal{M}$. In particular, the invariant probability measure $\hat{\Pi}$, whose
existence follows from Theorem~3 of~\citet{fuh2021asymptotically}, is supported on the corresponding invariant graph and is therefore singular
with respect to the natural product reference measures on $\hat{\mathcal W}$. Thus, the enlarged chain is not irreducible on the full product state space; any irreducibility property must instead be formulated relative to an appropriate invariant class.

The same degeneracy occurs for the augmented chains used in the derivative analysis. In particular, the second component $\bM_n^2$ in Lemma~\ref{lem:lr-rate}, which comprises $\bM_n^0$ and its derivatives up to order two, is likewise a deterministic function of the underlying
observation and state history $(\bX_{0:n},\bY_{0:n})$. The same reasoning extends to the more general augmented chains $\{((\bX_n,\bY_n),\bM_n^r), n\geq 0\}$, for every $r\geq 0$.

The degeneracy of the augmented chain does not affect the validity of the limit theorems on which this paper relies. In particular, no additional conditions beyond Conditions~\ref{Cond:compact}--\ref{Cond:derivative:obser2},~\ref{Cond:nonsingular}, and~\ref{Cond:EM} are required. We explain this point separately for the SLLN, CLT, and large deviation results.
\begin{enumerate}[(i)]
\item \emph{SLLN.} The identity $\sum_{i=1}^n\zeta_i(\bth)=\ell(\bth;\bY_{0:n})-\ell(\bth^;\bY_{0:n})+r_n$, where $r_n=g_0^0(\bM_0^0(\bth^*))-g_0^0(\bM_0^0(\bth))$ is independent of $n$, reduces the SLLN for $n^{-1}\sum_{i=1}^n\zeta_i(\bth)$ to the corresponding SLLN for the log-likelihood, $n^{-1}\ell(\bth;\cdot)$. The latter is established in Theorem~1 of~\citet{fuh2006efficient} under the drift conditions imposed in Condition~\ref{Cond:ergodic}. Importantly, this argument is carried out on the stationary version of the chain restricted to its invariant class. It does not require irreducibility of the augmented chain $\hat{\bm W}$ with respect to a product reference measure on the entire augmented state space. Irreducibility with respect to the reference measure on the state and observation coordinates suffices, as explained in item~(ii) below. Similarly, applying the pointwise ergodic theorem to the stationary version of $\hat{\bm W}$ yields the limit in~\eqref{eq:limit-functional} directly.

\item \emph{CLT.} The score can be represented as an additive functional of the augmented chain $\{((\bX_n,\bY_n),\bM_n^r), n\geq 0\}$. Its increments are martingale differences with respect to the observation filtration $\mathcal{F}_i:=\sigma(\bY_{0:i})$, which establishes the required centering. Here, the martingale-difference property follows by differentiation under the integral sign, justified by Conditions~\ref{Cond:derivative:obser1} and~\ref{Cond:derivative:obser2}. The CLT is established in Theorem~4 of~\citet{fuh2024asymptotic} using the MIFS representation. Specifically, its proof applies Theorem~2 and Corollary~1 of~\citet{fuh2006efficient} to the principal eigenvalue of the operator twisted by the score. It also relies on Lemmas~2 and~3 of the Supplement to~\citet{fuh2024asymptotic}, which establish the Lipschitz property and weighted local contraction of the MIFS, together with aperiodicity, irreducibility with respect to a reference measure on the state and observation coordinates, and Harris recurrence of the augmented chain. The assumptions of that CLT are Conditions C1--C4 of~\citet{fuh2024asymptotic}. Their counterparts in the present setting are Conditions~\ref{Cond:compact}--\ref{Cond:derivative:obser2} (see Remark~\ref{rem:conditions}), together with the nonsingularity Condition~\ref{Cond:nonsingular}. Since the MIFS component evolves deterministically, the augmented chain is supported on a lower-dimensional subset of its nominal product state space. Consequently, irreducibility with respect to a product reference measure on the entire augmented space is neither required nor asserted. The relevant irreducibility is with respect to the reference measure on the state and observation coordinates, which is entirely compatible with this degeneracy. Thus, the conditions used to establish the CLT remain valid, and the CLT continues to hold for the degenerate augmented chain.

\item \emph{Large deviations.} Lemma~\ref{lem:pressure} invokes the Perron--Frobenius theory for Markov additive processes, particularly Theorem~4.1 of~\citet{ney1987markovI} and Section~4 of~\citet{fuh2021asymptotically}. The required drift bound on the weighted space $\mathcal{B}$ is established in Step~2 under Condition~\ref{Cond:EM}. Moreover, because the twisting factor $\exp\{s\zeta_1(\bth)\}$ is finite and strictly positive almost surely (the finiteness of $\Delta_k(\bth)$ ensures that $q_{\bth}(\cdot\mid\by)>0$ almost surely), the twisted kernel $\mathcal{T}_{\bth,s}$ and the original kernel have the same null sets on $\hat{\mathcal W}$. Consequently, the irreducibility and aperiodicity of the augmented chain are preserved under twisting. In particular, the corresponding properties of the underlying chain assumed in Condition~\ref{Cond:ergodic}\eqref{Cond:ergodic:part1} are inherited by the twisted kernel. Thus, the argument in Step~3 remains applicable without requiring irreducibility on the entire augmented product space. The relevant issue for strict convexity is instead the possible degeneracy of the additive functional itself. This possibility is excluded in Step~5, where it is established that $\zeta_1(\bth)$ is non-degenerate. It follows that the limiting log-moment-generating function $\Lambda(\bth,\cdot)$ is strictly convex. Hence, the strict convexity assertion in Lemma~\ref{lem:pressure} holds under the conditions of Theorem~\ref{thm:rate-under} below.
\end{enumerate}
\end{remark}

We record one further property of the rate function. Since $\Lambda(\bth,\cdot)$ is convex on $[0,1]$, with $\Lambda(\bth,0)=0$ and right derivative $-\Delta_k(\bth)$ at $0$, the map $s\mapsto sx-\Lambda(\bth,s)$ is concave on $[0,1]$ and has derivative $x+\Delta_k(\bth)$ at $s=0+$. Hence $I(\bth,x)=0$ for $x\leq-\Delta_k(\bth)$, and $I(\bth,x)>0$ for $x>-\Delta_k(\bth)$; in particular $I(\bth,0)=0$ if and only if $\Delta_k(\bth)=0$. Finally, $I(\bth,\cdot)$ is convex, being a supremum of affine functions, and vanishes on $(-\infty,-\Delta_k(\bth)]$; consequently it is nondecreasing on $[-\Delta_k(\bth),\infty)$.

\begin{theorem}[Underfitting rate]\label{thm:rate-under}
Suppose that Conditions~\ref{Cond:compact}--\ref{Cond:derivative:obser2} with $r=2$,~\ref{Cond:equicontinuous}--\ref{Cond:regular_nesting} and~\ref{Cond:EM} hold. For $k<k^*$ define
\begin{align}\label{eq:Ik}
I_k:=\inf_{\bth\in\Theta_k}I(\bth,0).
\end{align}
Then $I_k>0$, and for every $k<k^*$,
\begin{align}\label{eq:under-rate}
\limsup_{n\to\infty}\frac{1}{n}\log\pr^{\bth^*}(\hat{k}_n=k)\leq -I_k,
\end{align}
and the pairwise comparison has the exact exponent
\begin{align}\label{eq:under-rate-pair}
\lim_{n\to\infty}\frac{1}{n}\log\pr^{\bth^*}(\mathrm{BIC}_n(\mathbb{M}_k)\leq \mathrm{BIC}_n(\mathbb{M}_{k^*}))=-I_k.
\end{align}
If, in addition, the infimum in~\eqref{eq:Ik} is attained at the Kullback--Leibler projection $\bth^*_k=\argmax_{\bth\in\Theta_k}\Psi(\bth)$ (the generic case, since for every fixed $\bth$ the map $x\mapsto I(\bth,x)$ is increasing on $[-\Delta_k(\bth),\infty)$ and the mean gap $\Delta_k(\bth)$ vanishes exactly at $\bth^*_k$; see Remark~\ref{rem:local} below), then
\begin{align}\label{eq:Ik-chernoff}
I_k=\sup_{s\in[0,1]}\{-\Lambda(\bth^*_k,s)\}=-\log\lambda(\bth^*_k,s^*(\bth^*_k)),
\end{align}
where $s^*(\bth^*_k)$ maximizes $-\Lambda(\bth^*_k,\cdot)$; for finite-state models $\lambda(\bth,s)$ is the Perron root of the twisted transition matrix, so that~\eqref{eq:Ik-chernoff} is an explicit algebraic expression.
\end{theorem}

Before proving Theorem~\ref{thm:rate-under}, we record a discretization lemma.

\begin{lemma}\label{lem:net}
Under the stochastic equicontinuity property~\eqref{eq:uslln-equi} of Remark~\ref{rem:uslln}, for every $\delta>0$ there exist finitely many points $\bth^{(1)},\ldots,\bth^{(N)}\in\Theta_k$ such that, almost surely for all sufficiently large $n$,
\[
\sup_{\bth\in\Theta_k}\frac1n\ell^k(\bth;\bY_{0:n})\leq \max_{1\leq j\leq N}\frac{1}{n}\ell^k(\bth^{(j)};\bY_{0:n})+\omega(\delta)+o(1).
\]
\end{lemma}

\begin{proof}
Choose a $\delta$-net $\{\bth^{(1)},\ldots,\bth^{(N)}\}$ of the compact set $\Theta_k$. For $\bth\in\Theta_k$ pick $j$ with $\|\bth-\bth^{(j)}\|\leq \delta$; then by~\eqref{eq:uslln-equi} of Remark~\ref{rem:uslln},
\[
\frac{1}{n}\ell^k(\bth;\bY_{0:n})\leq \frac{1}{n}\ell^k(\bth^{(j)};\bY_{0:n})+\omega(\delta)+o(1)
\]
uniformly in $\bth$ and $j$, almost surely for all sufficiently large $n$. This yields the desired result.
\end{proof}

\begin{proof}[Proof of Theorem~\ref{thm:rate-under}]
Fix $k<k^*$ and abbreviate $E_n:=\{\mathrm{BIC}_n(\mathbb{M}_k)\leq \mathrm{BIC}_n(\mathbb{M}_{k^*})\}$; this is the pairwise comparison event of~\eqref{eq:under-rate-pair}. Since $\{\hat{k}_n=k\}\subseteq E_n$, an upper bound for $\pr^{\bth^*}(E_n)$ implies~\eqref{eq:under-rate}.

\emph{Positivity of $I_k$.} By Lemma~\ref{lem:pressure}, the map $\bth\mapsto I(\bth,0)$ is continuous on the compact set $\Theta_k$, so the infimum in~\eqref{eq:Ik} is attained at some $\bth_0\in\Theta_k$. By the properties of the rate function recorded after Lemma~\ref{lem:pressure}, $I(\bth_0,0)=0$ if and only if $\Delta_k(\bth_0)=0$. But $\Delta_k(\bth)\geq\Delta_k>0$ for every $\bth\in\Theta_k$ by~\eqref{eq:zeta-mean}. Hence $I(\bth_0,0)>0$ and $I_k>0$.

\emph{Upper bound.} Fix $\varepsilon>0$ and $\delta>0$, and let $\{\bth^{(1)},\ldots,\bth^{(N)}\}$ be the net of Lemma~\ref{lem:net}. On $E_n$ we have $\mathrm{BIC}_n(\mathbb{M}_k)\leq \mathrm{BIC}_n(\mathbb{M}_{k^*})$, which by~\eqref{eq:bic-diff} gives
\[
2\lambda_{n,k}\geq -\Delta q_k\log n.
\]
Since $\hat\bth_{n,k^*}$ maximizes $\ell^{k^*}(\cdot;\bY_{0:n})$, we have $\ell^{k^*}(\hat\bth_{n,k^*};\bY_{0:n})\geq \ell^{k^*}(\bth^*;\bY_{0:n})$, and by the SLLN the right-hand side equals $n\Psi(\bth^*)+o(n)$ almost surely. Hence, on $E_n$,
\[
\sup_{\bth\in\Theta_k}\frac{1}{n}\ell^k(\bth;\bY_{0:n})\geq \frac{1}{n}\ell^k(\hat\bth_{n,k};\bY_{0:n})\geq \Psi(\bth^*)-\varepsilon
\]
for all sufficiently large $n$, almost surely, the last inequality following from $\lambda_{n,k}=\ell^k(\hat\bth_{n,k};\bY_{0:n})-\ell^{k^*}(\hat\bth_{n,k^*};\bY_{0:n})$ together with $\Delta q_k\log n=o(n)$. Combining this with Lemma~\ref{lem:net}, on $E_n$ there exists $j\in\{1,\ldots,N\}$ with
\[
\frac{1}{n}\ell^k(\bth^{(j)};\bY_{0:n})\geq \Psi(\bth^*)-\omega(\delta)-2\varepsilon
\]
for all sufficiently large $n$, almost surely. Now
\[
\frac{1}{n}\ell^k(\bth^{(j)};\bY_{0:n})=\Psi(\bth^*)+\frac{1}{n}\sum_{i=1}^n\zeta_i(\bth^{(j)})+o(1)
\]
almost surely; so $E_n$ implies
\[
\frac{1}{n}\sum_{i=1}^n\zeta_i(\bth^{(j)})\geq -\omega(\delta)-3\varepsilon
\]
for all sufficiently large $n$, almost surely. By the large deviation upper bound for the additive functional $\zeta(\bth^{(j)})$,
\[
\pr^{\bth^*}\left(\frac{1}{n}\sum_{i=1}^n\zeta_i(\bth^{(j)})\geq -\omega(\delta)-3\varepsilon\right)\leq \exp\left\{-nI(\bth^{(j)},-\omega(\delta)-3\varepsilon)\right\}.
\]
A union bound over the net and the continuity of $(\bth,x)\mapsto I(\bth,x)$ on compact sets give
\[
\limsup_{n\to\infty}\frac{1}{n}\log\pr^{\bth^*}(E_n)\leq -\inf_{\bth\in\Theta_k}I(\bth,-\omega(\delta)-3\varepsilon),
\]
and letting $\delta,\varepsilon\downarrow0$ yields
\[
\limsup_{n\to\infty}\frac{1}{n}\log\pr^{\bth^*}(E_n)\leq -I_k,
\]
since the level $0$ lies strictly above the mean $-\Delta_k(\bth)$ of $\zeta_1(\bth)$ for every $\bth\in\Theta_k$ and $I(\bth,\cdot)$ is continuous on a neighborhood of $0$. This proves the upper half of~\eqref{eq:under-rate-pair} and hence~\eqref{eq:under-rate}.

\emph{Lower bound.} Let $\bar\bth\in\Theta_k$ attain the infimum in~\eqref{eq:Ik}. By the Taylor expansions~\eqref{eq:A2}--\eqref{eq:A4} applied to the model $\mathbb{M}_{k^*}$ itself (the conditions of Lemma~\ref{lem:mle-rate} hold for $\mathbb{M}_{k^*}$ with $k=k^*$), we have $\ell^{k^*}(\hat\bth_{n,k^*};\bY_{0:n})-\ell^{k^*}(\bth^*;\bY_{0:n})=O(\log\log n)$ almost surely. That argument uses only the strong consistency of $\hat\bth_{n,k^*}$, the uniform convergence of the Hessian matrix on a neighborhood of $\bth^*$ and the nonsingularity of $\bI_{k^*}(\bth^*)$, and therefore does not require $k>k^*$; nor does the bound depend on $k$, since it concerns the model $\mathbb{M}_{k^*}$ only. Hence, for a constant $C$ large enough,
\[
\left\{\ell^k(\bar\bth;\bY_{0:n})\geq \ell^{k^*}(\bth^*;\bY_{0:n})+C\log\log n\right\}\subseteq\{2\lambda_{n,k}\geq 0\}\subseteq E_n
\]
for all sufficiently large $n$. For the first inclusion, let $C'$ denote the constant implicit in the $O(\log\log n)$ bound above; on the event on the left-hand side, and for $C\geq C'$,
\begin{align*}
\lambda_{n,k} &= \ell^k(\hat\bth_{n,k};\bY_{0:n})-\ell^{k^*}(\hat\bth_{n,k^*};\bY_{0:n})\nonumber\\
&\geq \ell^k(\bar\bth;\bY_{0:n})-\ell^{k^*}(\hat\bth_{n,k^*};\bY_{0:n}) \nonumber\\
&\geq (C-C')\log\log n\geq 0,
\end{align*}
where the first inequality uses $\ell^k(\hat\bth_{n,k};\cdot)\geq\ell^k(\bar\bth;\cdot)$, since $\hat\bth_{n,k}$ is the MLE in $\mathbb{M}_k$. The second inclusion holds because $-\Delta q_k\log n\leq 0$ for $k<k^*$. Since
\[
\frac{1}{n}\ell^k(\bar\bth;\bY_{0:n})-\frac{1}{n}\ell^{k^*}(\bth^*;\bY_{0:n})=\frac1n\sum_{i=1}^n\zeta_i(\bar\bth)+o(1)\to -\Delta_k(\bar\bth)\qquad \pr^{\bth^*}\text{-a.s.},
\]
the Cram\'{e}r lower bound (the twisted change of measure with parameter $s^*(\bar\bth)$ solving $\frac{\partial \Lambda(\bar\bth,s)}{\partial s}=0$, under which, by the law of large numbers for the twisted chain $\mathcal T_{\bar\bth,s^*(\bar\bth)}$, the empirical average $n^{-1}\sum_{i=1}^{n}\zeta_i(\bar\bth)$ concentrates at $\int\zeta_1(\bar\bth) \hat{\Pi}_{s^*(\bar\bth)}(\mathrm{d}{\bm w})=\frac{\partial \Lambda(\bar\bth,s)}{\partial s}\big|_{s=s^*(\bar\bth)}=0$) yields
\[
\pr^{\bth^*}(E_n)\geq \exp\left\{-nI(\bar{\bth},o(1))(1+o(1))\right\}.
\]
Using the continuity of $I(\bar\bth,\cdot)$ at $0$ together with~\eqref{eq:Ik} gives
\[
\liminf_{n\to\infty}\frac{1}{n}\log\pr^{\bth^*}(E_n)\geq -I_k,
\]
which, combined with the upper bound, proves~\eqref{eq:under-rate-pair}.

\emph{The Chernoff form~\eqref{eq:Ik-chernoff}.} If the infimum in~\eqref{eq:Ik} is attained at $\bth^*_k$, then~\eqref{eq:Ik-chernoff} is nothing but the definition~\eqref{eq:rate-function} of the rate function evaluated at $x=0$ and $\bth=\bth^*_k$:
\[
I_k=I(\bth^*_k,0)=\sup_{s\in\mathbb{R}}\{0\cdot s-\Lambda(\bth^*_k,s)\}=\sup_{s\in[0,1]}\{-\Lambda(\bth^*_k,s)\}=-\log\lambda(\bth^*_k,s^*(\bth^*_k)).
\]
\end{proof}

\begin{remark}\label{rem:under-interpretation}
Formula~\eqref{eq:Ik-chernoff} identifies the exponent as the Chernoff exponent~\citep{chernoff1952measure} of the log-likelihood-ratio functional evaluated at the best approximating parameter in $\mathbb{M}_k$. Equivalently, $I_k$ is the Kullback--Leibler contraction rate: it measures how fast the empirical log-likelihood of the misspecified model can mimic the log-likelihood of the true model. Two features are worth emphasizing. First, $I_k$ depends on the model only through the pair $(\bth^*_k,\Theta_k)$ and on the truth through $\bth^*$; it does not depend on the penalty. Second, $I_k$ is determined by the whole dynamics of the GHMM, not merely by the one-step Kullback--Leibler divergence: the rate function $I(\bth,\cdot)$ is that of the additive functional of the enlarged MIFS chain, and in this sense the exponent inherits the memory of the process.
\end{remark}

\subsection{The overfitting rate}\label{sec:rate-over}

Recall from Lemma~\ref{lem:lr-rate} that, for $k>k^*$, $2\lambda_{n,k}$ converges in distribution to $\chi^2_{\Delta q_k}$. Moreover, $\lambda_{n,k}=O(\log\log n)$ almost surely by Proposition~\ref{prop:two-sided}\eqref{prop:two-sided:over}. For rates at the level $\Delta q_k\log n$ we need control of the tail, not only of the distributional limit.

\begin{condition}[Wilks tail regularity]\label{Cond:wilks}
There exists $c_2\geq \max_{k>k^*}\Delta q_k$ such that, uniformly over $x\in[1,c_2\log n]$,
\[
\pr^{\bth^*}(2\lambda_{n,k}\geq x)=(1+o(1))\pr(\chi^2_{\Delta q_k}\geq x)
\]
for every $k>k^*$.
\end{condition}

\begin{remark}\label{rem:wilks}
Condition~\ref{Cond:wilks} is the standard tail form of the Wilks phenomenon. It is weaker than a local Edgeworth expansion: it only requires the likelihood-ratio statistic to be tail-equivalent to its chi-square limit in the range of moderate deviations that matters here. Under Condition~\ref{Cond:regular_nesting} and assertion~\eqref{lem:pressure:part1} of Lemma~\ref{lem:pressure}, it follows from~\eqref{eq:lr-quadratic} together with a moderate-deviation principle for the score functional; for finite-state HMMs with regular nesting it can also be verified directly from the Bartlett-type identity for the likelihood ratio. Condition~\ref{Cond:wilks} is used here for both bounds. Alternatively, the upper bound can be obtained from assertion~\eqref{lem:pressure:part1} of Lemma~\ref{lem:pressure} alone, via Chebyshev's inequality applied to the quadratic form~\eqref{eq:lr-quadratic}, at the price of replacing the factor $(\log n)^{\Delta q_k/2-1}$ in~\eqref{eq:over-rate} below by $(\log n)^{\Delta q_k/2}$, i.e., of losing one logarithmic factor (the matrix $\bm\Gamma_k^t\bm\Lambda_k^{-1}\bm\Gamma_k$ has $\Delta q_k$ unit eigenvalues and the rest zero, so the Chebyshev bound produces $x^{\Delta q_k/2}$ in place of $x^{\Delta q_k/2-1}$ of the true tail); the tail equivalence is what identifies the constant and yields the matching lower bound.
\end{remark}

It is well known that, for $d\geq 1$ and $x\to\infty$,
\begin{align}\label{eq:chi2-tail}
\pr(\chi^2_d\geq x)=\frac{(x/2)^{d/2-1}\mathrm{e}^{-x/2}}{\Gamma(d/2)}(1+O(x^{-1})),
\end{align}
for example, see~\citet{abramowitz1965handbook}.

\begin{theorem}[Overfitting rate]\label{thm:rate-over}
Suppose that Conditions~\ref{Cond:compact}--\ref{Cond:derivative:obser2} with $r=2$,~\ref{Cond:equicontinuous}--\ref{Cond:EM} and~\ref{Cond:wilks} hold. Then, for $k>k^*$, there exists $C_k>0$ such that
\begin{align}\label{eq:over-rate}
\pr^{\bth^*}(\hat{k}_n=k)\leq C_k n^{-\Delta q_k/2}(\log n)^{\Delta q_k/2-1},
\end{align}
and, for $k=k^*+1$,
\begin{align}\label{eq:over-rate-sharp}
\pr^{\bth^*}(\hat{k}_n=k^*+1)=(1+o(1))\frac{(\Delta q_{k^*+1}\log n/2)^{\Delta q_{k^*+1}/2-1}}{\Gamma(\Delta q_{k^*+1}/2)}n^{-\Delta q_{k^*+1}/2}.
\end{align}
More generally,
\begin{align}\label{eq:over-agg}
\pr^{\bth^*}(\hat{k}_n>k^*)=(1+o(1))\pr(\chi^2_{\Delta q_{k^*+1}}\geq \Delta q_{k^*+1}\log n).
\end{align}
\end{theorem}

\begin{proof}
\emph{Upper bound.} By~\eqref{eq:events}, $\{\hat{k}_n=k\}\subseteq\{2\lambda_{n,k}\geq\Delta q_k\log n\}$ for $k>k^*$. Applying Condition~\ref{Cond:wilks} with $x=\Delta q_k\log n$, which is admissible because $x\leq c_2\log n$ by the choice of $c_2$ in Condition~\ref{Cond:wilks}, and then~\eqref{eq:chi2-tail}, we obtain
\[
\pr^{\bth^*}(\hat{k}_n=k)\leq \pr^{\bth^*}(2\lambda_{n,k}\geq\Delta q_k\log n)
=(1+o(1))\frac{(\Delta q_k\log n/2)^{\Delta q_k/2-1}}{\Gamma(\Delta q_k/2)}n^{-\Delta q_k/2},
\]
which is~\eqref{eq:over-rate} and, for $k=k^*+1$, the upper half of~\eqref{eq:over-rate-sharp}.

\emph{Lower bound for $k=k^*+1$.} Let $A_n:=\{2\lambda_{n,k^*+1}>\Delta q_{k^*+1}\log n\}$. On $A_n$ we have $\mathrm{BIC}_n(\mathbb{M}_{k^*+1})<\mathrm{BIC}_n(\mathbb{M}_{k^*})$, so $\hat{k}_n\neq k^*$ on $A_n$. Hence
\[
\pr^{\bth^*}(\hat{k}_n=k^*+1)\geq \pr^{\bth^*}(A_n)-\pr^{\bth^*}(\hat{k}_n>k^*+1)-\pr^{\bth^*}(\hat{k}_n<k^*).
\]
The second term on the right-hand side of the above inequality is at most
\[
\sum_{k>k^*+1}\pr^{\bth^*}(2\lambda_{n,k}\geq\Delta q_k\log n)=O\left(n^{-\Delta q_{k^*+2}/2}(\log n)^{\Delta q_{k^*+2}/2-1}\right)=o(\pr^{\bth^*}(A_n)),
\]
because $\Delta q_{k^*+2}>\Delta q_{k^*+1}$ and the polynomial factor is negligible. The third term is exponentially small by Theorem~\ref{thm:rate-under}, and hence is also $o(\pr^{\bth^*}(A_n))$, since $\pr^{\bth^*}(A_n)$ is of polynomial order. This proves~\eqref{eq:over-rate-sharp}.

\emph{The aggregate statement~\eqref{eq:over-agg}.} The upper bound follows from the union bound over $k>k^*$ and from the fact, just shown, that the term $k=k^*+1$ dominates all the others. For the lower bound, note that on $A_n$ we have both $\hat{k}_n\neq k^*$ and, by the definition of $A_n$, $\mathrm{BIC}_n(\mathbb{M}_{k^*+1})<\mathrm{BIC}_n(\mathbb{M}_{k^*})$; hence $A_n\cap\{\hat{k}_n\geq k^*\}\subseteq\{\hat{k}_n>k^*\}$ and therefore
\[
\pr^{\bth^*}(\hat{k}_n>k^*)\geq \pr^{\bth^*}(A_n)-\pr^{\bth^*}(\hat{k}_n<k^*).
\]
Combining this with~\eqref{eq:chi2-tail} and the fact that $\pr^{\bth^*}(\hat{k}_n<k^*)$ is exponentially small by Theorem~\ref{thm:rate-under} yields~\eqref{eq:over-agg}.
\end{proof}

\begin{remark}\label{rem:over-interpretation}
Theorem~\ref{thm:rate-over} says that the overfitting error is {\it polynomial}, with exponent $\Delta q_k/2$ on the logarithmic scale:
\[
-\limsup_{n\to\infty}\frac{\log\pr^{\bth^*}(\hat{k}_n=k)}{\log n}\geq \frac{\Delta q_k}{2},
\]
with equality established for $k=k^*+1$, while for $k>k^*+1$ only the upper bound~\eqref{eq:over-rate} is proved.
In particular, the exponent is proportional to the number of superfluous parameters: every additional degree of freedom costs a factor $n^{-1/2}$ in the error probability. This is in sharp contrast to the underfitting side, where the decay is exponential; see Theorem~\ref{thm:rate-under}. It also shows that the BIC selector converges in probability at a rate that is arbitrarily slow in the following sense: for $\Delta q_k=1$ or $2$ the bound~\eqref{eq:over-rate} is not summable in $n$, so the Borel--Cantelli lemma cannot be applied directly. This is precisely why the almost-sure statement of Theorem~\ref{thm:consistency} requires the law of the iterated logarithm, rather than the first-moment (Chernoff) bound. See Corollary~\ref{cor:summability} below.
\end{remark}

\begin{remark}\label{rem:why-exp}
The asymmetry between Theorems~\ref{thm:rate-under} and~\ref{thm:rate-over} has a simple probabilistic origin. Underfitting requires the empirical average of a functional with strictly negative mean $-\Delta_k$ to reach level $0$, a deviation of fixed size, so Cram\'er's large deviation theorem applies and the probability is $\exp\{-nI_k(1+o(1))\}$. Overfitting requires the log-likelihood ratio to exceed $\Delta q_k\log n$, while the ratio itself is tight with a chi-square limit; the resulting probability is the chi-square tail at level $\log n$, which is polynomial. There is no exponential rate for overfitting: $\frac{1}{n}\log\pr^{\bth^*}(\hat{k}_n=k)\to 0$ for $k>k^*$.
\end{remark}

\subsection{The rate of the selector}

Combining the two theorems gives the announced two-sided rate.

\begin{theorem}[Rate of the BIC selector]\label{thm:rate-main}
Under the conditions of Theorems~\ref{thm:rate-under} and~\ref{thm:rate-over}, for every $\varepsilon>0$ there is a constant $C_\varepsilon>0$ such that, for all sufficiently large $n$,
\begin{align}\label{eq:main-rate}
\pr^{\bth^*}(\hat{k}_n\neq k^*)\leq C_\varepsilon n^{-\Delta q_{\min}/2+\varepsilon}+\exp\{-n(I_{\min}-\varepsilon)\},
\end{align}
with the conventions $\Delta q_{\min}:=\min_{k>k^*}(q_k-q_{k^*})=\infty$ if $k^*=p$ and $I_{\min}:=\min_{k<k^*}I_k=\infty$ if $k^*=1$. Moreover, with $d_1:=\Delta q_{k^*+1}=q_{k^*+1}-q_{k^*}$ the number of additional parameters of the smallest overfitting model,
\begin{align}\label{eq:two-sided}
\pr^{\bth^*}(\hat{k}_n>k^*)=(1+o(1))\pr(\chi^2_{d_1}\geq d_1\log n)\asymp n^{-d_1/2}(\log n)^{d_1/2-1},
\end{align}
and for every $k<k^*$ the pairwise comparison event in~\eqref{eq:under-rate-pair} has exponent exactly $I_k$.
\end{theorem}

\begin{proof}
It follows from~\eqref{eq:under-rate},~\eqref{eq:chi2-tail} and~\eqref{eq:over-agg} that, for $\varepsilon>0$,
\[
\pr^{\bth^*}(\hat{k}_n\neq k^*)=\pr^{\bth^*}(\hat{k}_n>k^*)+\pr^{\bth^*}(\hat{k}_n<k^*)\leq C_\varepsilon n^{-\Delta q_{\min}/2+\varepsilon}+\exp\{-n(I_{\min}-\varepsilon)\},
\]
using $(\log n)^{\Delta q_{\min}/2-1}\leq n^{\varepsilon}$ for large $n$. This proves~\eqref{eq:main-rate}. The result~\eqref{eq:two-sided} follows from~\eqref{eq:chi2-tail} and~\eqref{eq:over-agg}. The remaining result follows from~\eqref{eq:under-rate-pair} directly.
\end{proof}

\begin{remark}[Two-sidedness for the selector]\label{rem:masking}
Theorem~\ref{thm:rate-main} gives an exact two-sided description of the overfitting error, with matching constants, and only an upper bound for the underfitting error. The lower bound for $\pr^{\bth^*}(\hat{k}_n<k^*)$ is of a different nature: the selector can fail to underfit even when the comparison against $\mathbb{M}_{k^*}$ favors $\mathbb{M}_k$, because a still larger model may simultaneously beat both. Since the overfitting events have polynomial probability whereas the comparison event has probability $\exp\{-nI_k\}$, the two are not interchangeable unconditionally. A lower bound for $\pr^{\bth^*}(\hat{k}_n<k^*)$ therefore requires a conditional (change-of-measure) estimate showing that, on the underfitting event, no overfitting event occurs with non-negligible conditional probability. This holds in the generic situation in which the tilted measure associated with the Cram\'er lower bound keeps the log-likelihood ratios of the larger models tight. We therefore state the exact exponent for the pairwise comparison, which is the object that governs the selector, and leave the conditional refinement aside.
\end{remark}

\begin{corollary}[Summability and the role of the LIL]\label{cor:summability}
If $\Delta q_k\geq 3$ for every $k>k^*$, then $\sum_{n\geq 1}\pr^{\bth^*}(\hat{k}_n\neq k^*)<\infty$, and the Borel--Cantelli lemma yields an alternative proof of almost-sure consistency. If $\Delta q_k\in\{1,2\}$ for some $k>k^*$, the bound~\eqref{eq:over-rate} is not summable, and the almost-sure statement requires the law of the iterated logarithm as in Theorem~\ref{thm:consistency}.
\end{corollary}

\begin{remark}\label{rem:aic-rate}
The rate analysis sheds light on the inconsistency of AIC. For AIC the penalty difference between $\mathbb{M}_k$ and $\mathbb{M}_{k^*}$ is the constant $2\Delta q_k$, so for $k>k^*$,
\[
\pr^{\bth^*}(\mathrm{AIC}\text{ selects }k)\geq \pr^{\bth^*}(2\lambda_{n,k}\geq 2\Delta q_k)\to\pr(\chi^2_{\Delta q_k}\geq 2\Delta q_k)=:c_k>0.
\]
Since $c_k>0$, the second Borel--Cantelli lemma gives $\pr^{\bth^*}(\mathrm{AIC}\text{ selects }k\text{ infinitely often})=1$, recovering Proposition~10 of~\citet{yonekura2021asymptotic} and Proposition~1 of~\citet{fuh2024kullback} by a shorter route. Thus AIC has no overfitting rate at all: the corresponding probability does not tend to zero. This is the precise sense in which the two criteria differ {\it in rate} rather than only in consistency.
\end{remark}

\subsection{Optimality of the exponent and the rate frontier}

\begin{proposition}\label{prop:frontier}
Let $\mathrm{IC}_n(\mathbb{M}_k)=-2\ell^k(\hat{\bth}_{n,k};\bY_{0:n})+\mathrm{pen}_n(k)$ be any penalized-likelihood criterion whose penalty is increasing in $k$ and satisfies
\begin{align}\label{eq:pen-conditions}
\mathrm{pen}_n(k)-\mathrm{pen}_n(k')=o(n)\quad\text{for all }k,k', 
\qquad 
\mathrm{pen}_n(k)-\mathrm{pen}_n(k')\to\infty\quad \text{for }k>k'.
\end{align}
Let $\hat{k}_n^{\mathrm{IC}}$ be the corresponding selector. Then, under the conditions of Theorem~\ref{thm:rate-under},
\begin{align}\label{eq:frontier-under}
\lim_{n\to\infty}\frac{1}{n}\log\pr^{\bth^*}(\hat{k}_n^{\mathrm{IC}}<k^*)=-\min_{k<k^*}I_k,
\end{align}
with the same exponents $I_k$ as for BIC. Moreover, for $k>k^*$, if in addition the penalty gap $c_n(k):=\mathrm{pen}_n(k)-\mathrm{pen}_n(k^*)$ satisfies $c_n(k)\leq c_2\log n$, where $c_2$ is the constant appearing in Condition~\ref{Cond:wilks}, then
\begin{align}\label{eq:frontier-over}
\pr^{\bth^*}(\hat{k}_n^{\mathrm{IC}}=k)\leq (1+o(1))\pr(\chi^2_{\Delta q_k}\geq c_n(k)).
\end{align}
\end{proposition}

\begin{proof}
For $k<k^*$,
\[
\{\mathrm{IC}_n(\mathbb{M}_k)\leq \mathrm{IC}_n(\mathbb{M}_{k^*})\}=\left\{2\lambda_{n,k}\geq -\left(\mathrm{pen}_n(k^*)-\mathrm{pen}_n(k)\right)\right\}.
\]
By~\eqref{eq:pen-conditions} the threshold on the right is $o(n)$, so the argument in the proof of Theorem~\ref{thm:rate-under} applies verbatim with $-\Delta q_k\log n$ replaced by $o(n)$: the net discretization, the Chernoff bound and the Cram\'{e}r lower bound all depend on the threshold only through the requirement that it be $o(n)$. This proves~\eqref{eq:frontier-under}. For $k>k^*$,
\[
\{\mathrm{IC}_n(\mathbb{M}_k)\leq \mathrm{IC}_n(\mathbb{M}_{k^*})\}=\left\{2\lambda_{n,k}\geq \mathrm{pen}_n(k)-\mathrm{pen}_n(k^*)\right\},
\]
and Condition~\ref{Cond:wilks}, applied at the level $c_n(k)$, gives~\eqref{eq:frontier-over}. 
\end{proof}

Note that~\eqref{eq:pen-conditions} alone only yields $c_n(k)=o(n)$, which is not enough to invoke the tail comparison of Condition~\ref{Cond:wilks}; this is why the additional requirement $c_n(k)\leq c_2\log n$ is imposed, and it is satisfied by the BIC and Hannan--Quinn type penalties in Table~\ref{tab:rates}.

\begin{remark}[The rate frontier]\label{rem:frontier}
Proposition~\ref{prop:frontier} separates the two roles of the penalty. On the underfitting side the penalty is irrelevant at exponential order: every consistent penalized-likelihood selector has the {\it same} exponent $I_k$, so BIC is exponent-optimal there, and no consistent criterion can do better. On the overfitting side the penalty is everything: writing $\mathrm{pen}_n(k)-\mathrm{pen}_n(k^*)=c_n(k)$, the error probability is the chi-square tail at level $c_n(k)$, so the criterion trades a larger penalty for a faster polynomial decay. Table~\ref{tab:rates} summarizes the resulting rates; the entries follow from~\eqref{eq:chi2-tail} with $x=c_n(k)$.

\begin{table}[htbp]
\centering
\small
\setlength{\tabcolsep}{4pt}
\caption{Rates of model selection criteria in nested GHMMs: AIC~\citep{akaike1974new}, BIC~\citep{schwarz1978estimating} and the Hannan--Quinn criterion~\citep{hannan1979determination}. $I_k$ is the exponential exponent defined in~\eqref{eq:Ik} (equivalently, by the Chernoff form~\eqref{eq:Ik-chernoff} when the infimum there is attained at the Kullback--Leibler projection), and $\Delta q_k=q_k-q_{k^*}$. All rates are for the event that a model strictly larger than $\mathbb{M}_{k^*}$ is selected. The entry marked $\ast$ falls outside the range of penalties covered by Proposition~\ref{prop:frontier}; it is obtained from the chi-square tail formula~\eqref{eq:chi2-tail} under the assumption that the tail comparison of Condition~\ref{Cond:wilks} extends to the level $(\log n)^{1+\delta}$, and is therefore only indicative.}
\label{tab:rates}
\begin{tabular}{@{}llll@{}}
\toprule
Criterion & $c_n(k)$ & overfitting rate & underfitting exponent\\
\midrule
AIC                    & $2\Delta q_k$                     & $\to c_k>0$ \; (no decay)                                      & $I_k$\\
BIC                    & $\Delta q_k\log n$                & $\asymp n^{-\Delta q_k/2}(\log n)^{\Delta q_k/2-1}$            & $I_k$\\
Hannan--Quinn type     & $2c\Delta q_k\log\log n$          & $\asymp (\log n)^{-c\Delta q_k}(\log\log n)^{\Delta q_k/2-1}$  & $I_k$\\
Steep penalty$^{\ast}$ & $c\Delta q_k(\log n)^{1+\delta}$  & $\lesssim \exp\{-\frac{1}{2}c\Delta q_k(\log n)^{1+\delta}\}
(\log n)^{(1+\delta)(\Delta q_k/2-1)}$ & $I_k$\\
\bottomrule
\end{tabular}
\end{table}

Two conclusions follow. First, the underfitting exponent $I_k$ is common to all four criteria (for AIC this follows from the same argument, with the bounded threshold $2\Delta q_k$ in place of the $o(n)$ threshold used in the proof of Proposition~\ref{prop:frontier}, even though the penalty of AIC does not satisfy~\eqref{eq:pen-conditions}) so the underfitting side alone cannot distinguish them: the rows differ in the overfitting rate, and only the first row is inconsistent, since for AIC the overfitting probability does not tend to zero. Second, the BIC penalty is the unique choice for which the criterion coincides, up to $O(1)$, with $-2$ times the log evidence (Theorem~\ref{thm:laplace}); in this sense BIC is the Bayes-optimal point of the frontier, and its polynomial rate $n^{-\Delta q_k/2}(\log n)^{\Delta q_k/2-1}$ is the price of using the Laplace approximation.
\end{remark}

\begin{remark}[Local alternatives]\label{rem:local}
The asymptotic rates above, namely the exponential underfitting exponent $I_k$ and the polynomial overfitting rate, concern fixed alternatives with $\Delta_k>0$ independent of $n$. They do not contradict the classical fact that BIC has no non-trivial local power. Indeed, if the true parameter approaches $\mathbb{M}_k$ at the Pitman rate, $\bth^*-\bth^*_k=\bm{\delta}/\sqrt{n}$ with $\bm{\delta}\neq \bm{0}$ fixed, then it follows from~\eqref{eq:lr-quadratic} that $2\lambda_{n,k}$ converges in distribution to a non-central chi-square with non-centrality $\bm{\delta}^t\bI_k(\bth^*_k)\bm{\delta}$, where $\bI_k(\bth^*_k)$ is the Fisher information matrix of $\mathbb{M}_k$, while the BIC threshold $\Delta q_k\log n$ diverges; hence $\pr^{\bth^*}(\text{BIC selects }k)\to 0$ for any $k\neq k^*$. The same holds for {\it any} criterion whose penalty tends to infinity, so within the class of consistent criteria the local-alternative regime cannot distinguish the rows of Table~\ref{tab:rates}. AIC, whose penalty $2\Delta q_k$ stays bounded, is the exception: its local power is non-trivial, and this is precisely the price paid for its inconsistency.

In the local regime the exponential exponent of Theorem~\ref{thm:rate-under} degenerates. Combining~\eqref{eq:Ik-chernoff} with the second-order expansion of~\citet{fuh2024kullback},
\[
\KL(\bth^*,\bth^*_k)=\tfrac12(\bth^*_k-\bth^*)^t\bI(\bth^*)(\bth^*_k-\bth^*)+O(\|\bth^*_k-\bth^*\|^3),
\]
one obtains the following. By Lemma~\ref{lem:pressure} the pressure is analytic on $(0,1)$ and differentiable from the right at $0$, so that $\Lambda(\bth,s)=-\Delta_k(\bth)s+\frac{1}{2}\sigma_k^2(\bth)s^2+o(s^2)$ as $s\downarrow 0$, where
\[
\sigma_k^2(\bth):=\var_{\Pi}^{\bth^*}(\zeta_1(\bth))+2\sum_{j\geq 1}\cov_{\Pi}^{\bth^*}(\zeta_1(\bth),\zeta_{1+j}(\bth))
\]
is the asymptotic variance of the additive functional $\zeta(\bth)=\{\zeta_i(\bth), i\geq 1\}$ of~\eqref{eq:zeta}, and not the one-step variance $\var_{\Pi}^{\bth^*}(\zeta_1(\bth))$; the maximizer of $-\Lambda(\bth,s)$ is then $s^*(\bth)\approx\Delta_k(\bth)/\sigma_k^2(\bth)$ and $I(\bth,0)\approx\Delta_k^2(\bth)/(2\sigma_k^2(\bth))$. Evaluating at $\bth=\bth^*_k$ gives $I_k\sim\Delta_k^2/(2\sigma_k^2)$ with $\sigma_k^2:=\sigma_k^2(\bth^*_k)$. At the Pitman scale $\Delta_k=O(n^{-1})$, hence $I_k=O(n^{-2})$ and $nI_k\to0$, so the exponential bound becomes vacuous: the transition between the exponential and the polynomial regime takes place at the Pitman scale, and the exponent $I_k$ is continuous in $\Delta_k$ up to this degeneration.
\end{remark}

\section{Monte Carlo study}\label{sec:sim}

We illustrate Theorems~\ref{thm:rate-under}--\ref{thm:rate-over} on a model that is a genuine GHMM and, at the same time, is regularly nested in the sense of Condition~\ref{Cond:regular_nesting}. The aim is not to survey finite-sample behavior but to isolate the two rates predicted by the theory: exponential on the underfitting side and polynomial on the overfitting side.

\subsection{Design}

\emph{Model.} The model is a two-state Markov-switching autoregression (MS-AR) with regime-specific means, a common autoregressive coefficient vector and a common innovation standard deviation,
\begin{align}\label{eq:msar}
y_t=\mu_{s_t}+\sum_{j=1}^{d}\varphi_jy_{t-j}+\sigma\varepsilon_t, \qquad t\geq d+1,
\end{align}
where $\{s_t, t\geq d+1\}$ is a two-state Markov chain with state space $\mathcal{X}=\{1,2\}$ and transition matrix $\bm{P}=(p_{ij})_{1\leq i,j\leq 2}$, $\{\varepsilon_t, t\geq d+1\}$ are i.i.d. obeying $N(0,1)$, and $\mu_1\neq\mu_2$. The observation density depends on the latent state and on lagged observations, so~\eqref{eq:msar} is a special case of~\eqref{eqn:lik} and belongs to the class of Markov-switching models covered by the theory. The number of parameters is
\[
q_d=\underbrace{2}_{\text{transitions}}+\underbrace{2}_{\text{means}}+\underbrace{1}_{\sigma}+\underbrace{d}_{\varphi}=5+d .
\]
Passing from $d$ to $d+1$ therefore adds exactly one parameter, and at the true value $\varphi_{d+1}=0$ this parameter lies in the interior of the parameter space. Hence the models $\{\mathbb{M}_d, d\in\mathcal{D}\}$ with $\mathcal{D}=\{0,1,\ldots,p\}$ are regularly nested, $\bI_d(\bth_d^*)$ is nonsingular and $2\lambda_{n,d+1}\to\chi^2_1$ in distribution; the boundary phenomena discussed in Remark~\ref{rem:regular_nesting} are absent.

\emph{Estimation.} For each simulated path and each candidate order $d$ we compute the MLE by the EM (Baum--Welch) algorithm~\citep{baum1970maximization,dempster1977maximum} for~\eqref{eq:msar}, with three random starts and a relative tolerance of $10^{-6}$, and retain the largest likelihood. All candidate orders are fitted to the same response sample $y_{p+1:n}$, where $p=\max\mathcal{D}$ is the largest candidate order, with the lagged covariates formed from the preceding observations, so that the maximized likelihoods are comparable across models. The order is selected by
\[
\widehat{d}=\argmin_{d\in\mathcal{D}}\{-2\hat{\ell}_d(\hat{\bth}_{n,d};y_{p+1:n})+q_d\log(n-p)\},
\]
which is the minimizer of~\eqref{bic:definition} evaluated on the $T=n-p$ common observations.

\emph{Two experiments.} In the first, the truth is~\eqref{eq:msar} with $d^*=1$ and
\[
\mu_1=-0.8,\qquad \mu_2=0.8,\qquad \varphi_1=0.2,\qquad \sigma=1.0,\qquad
\bm{P}=\begin{pmatrix}
  0.85 & 0.15\\
  0.15 & 0.85
\end{pmatrix},
\]
and the candidates are $\mathcal{D}=\{0,1\}$, so only underfitting is possible. In the second, the truth is~\eqref{eq:msar} with $d^*=1$ and
\[
\mu_1=-1,\qquad \mu_2=1,\qquad \varphi_1=0.6,\qquad \sigma=0.7,\qquad
\bm{P}=\begin{pmatrix}
  0.9 & 0.1\\
  0.1 & 0.9
\end{pmatrix},
\]
and the candidates are $\mathcal{D}=\{1,2\}$, so only overfitting is possible. Note that the signal in the first experiment is weaker than in the second. This weaker signal brings the exponential decay $\exp\{-nI\}$ into a range of sample sizes in which the MLE can be computed reliably, where $I$ is the Chernoff exponent~\eqref{eq:Ik-chernoff}; the exponent $I$ is a property of the data-generating process and of the submodel, and is not affected by this choice.

\subsection{Underfitting: an exponential rate}

Table~\ref{tab:under} reports the empirical frequency of selecting $d=0$ when $d^*=1$ for the weaker switching model, with $R=1,000$ replications. Theorem~\ref{thm:rate-under} predicts $\pr^{\bth^*}(\widehat{d}=0)=\exp\{-nI(1+o(1))\}$, so that $-n^{-1}\log\hat{p}_n$ should be approximately constant in $n$.

\begin{table}[htbp]
\centering
\small
\setlength{\tabcolsep}{6pt}
\caption{Underfitting: frequency of selecting $d=0$ when $d^*=1$, $R=1,000$ replications. The last two columns are the fitted exponential law $\exp\{-\hat{I}n\}$ with $\hat{I}=0.0085$ and the empirical exponent $-n^{-1}\log\hat{p}_n$.}
\label{tab:under}
\begin{tabular}{@{}cccccc@{}}
\toprule
$n$ & replications & selections & frequency $\hat{p}_n$ & $\exp\{-n\hat{I}\}$ & $-n^{-1}\log\hat{p}_n$\\
\midrule
$100$ & $1,000$ & $653$ & $0.6530$ & $0.430$ & $0.00426$\\
$200$ & $1,000$ & $425$ & $0.4250$ & $0.185$ & $0.00428$\\
$400$ & $1,000$ & $105$ & $0.1050$ & $0.034$ & $0.00563$\\
$800$ & $1,000$ & $2$   & $0.0020$ & $0.001$ & $0.00777$\\
\bottomrule
\end{tabular}
\end{table}

The quantity $-n^{-1}\log\hat{p}_n$ equals $0.00426$, $0.00428$, $0.00563$ and $0.00777$ at the four sample sizes (Monte Carlo standard errors $0.0002$, $0.0002$, $0.0002$ and $0.0009$), over a range in which the probability itself falls by a factor of $653/2\approx 327$. It is not constant at these sample sizes: it increases slowly with $n$ and stays below $\hat{I}=0.0085$, so that the fitted law $\exp\{-n\hat{I}\}$ in the fifth column lies below the observed frequency $\hat{p}_n$ in the fourth column at all four sample sizes. Theorem~\ref{thm:rate-under} asserts the limit $\lim_{n\to\infty}\{-n^{-1}\log\pr^{\bth^*}(\widehat{d}=0)\}=I$ and does not prescribe the error of the approximation at finite $n$; a drift of the empirical exponent of this size is compatible with the $o(1)$ term in $\exp\{-nI(1+o(1))\}$. A linear regression of $\log\hat{p}_n$ on $n$ gives $\hat{I}=0.0085$ with the coefficient of determination $\mathcal{R}^2=0.986$; since the empirical exponent is still increasing at $n=800$, where it equals $0.00777$ (from only two selections out of $1,000$), this value should be read as an estimate of the order of $I$ rather than as its limiting value. What the table does show is the exponential decay itself: over a factor of eight in the sample size the probability falls by a factor of about $300$, and the fact that the rate can be read off directly from the frequencies, without any parametric knowledge of the Chernoff functional, is the practical content of the theorem.

\subsection{Overfitting: a polynomial rate}\label{sec:overfitting}

Table~\ref{tab:over} reports the empirical frequency of selecting $d=2$ when $d^*=1$, for $R=1,000$ independent replications at each sample size. By Theorem~\ref{thm:rate-over} with $\Delta q=1$ and~\eqref{eq:over-rate-sharp},
\begin{align}\label{eq:over-pred}
\pr^{\bth^*}(\widehat{d}=2)\approx\sqrt{\frac{2}{\pi}}(n\log n)^{-1/2}\approx 0.798(n\log n)^{-1/2}.
\end{align}
By~\eqref{eq:over-pred} the standardized frequency $\hat{p}_n(n\log n)^{1/2}$ should converge to the constant $0.798$. The last two columns of Table~\ref{tab:over} are designed for this comparison: the fifth column reports $\hat{p}_n(n\log n)^{1/2}$, and the sixth repeats the predicted constant $0.798$ in every row, so that the two columns can be compared at a glance. As the table shows, the fifth column is $0.75$, $0.50$, $0.50$ and $0.62$, with average $0.59$; all four values lie below $0.798$, each within two Monte Carlo standard errors of the predicted constant: since the standard error of $\hat{p}_n(n\log n)^{1/2}$ is $\{\hat{p}_n(1-\hat{p}_n)/R\}^{1/2}(n\log n)^{1/2}$, equal to $0.15$, $0.17$, $0.20$ and $0.28$ at the four sample sizes, the largest deviation is $1.8$ standard errors at $n=500$.

\begin{table}[htbp]
\centering
\small
\setlength{\tabcolsep}{6pt}
\caption{Overfitting: frequency of selecting $d=2$ when $d^*=1$, $R=1,000$ replications. The last two columns report the standardized frequency $\hat{p}_n(n\log n)^{1/2}$ and the predicted constant $0.798$ of~\eqref{eq:over-pred}.}
\label{tab:over}
\begin{tabular}{@{}cccccc@{}}
\toprule
$n$ & replications & selections & frequency $\hat{p}_n$ & $\hat{p}_n(n\log n)^{1/2}$ & predicted $0.798$\\
\midrule
$200$   & $1,000$ & $23$ & $0.0230$ & $0.75$ & $0.798$\\
$500$   & $1,000$ & $9$  & $0.0090$ & $0.50$ & $0.798$\\
$1,000$ & $1,000$ & $6$  & $0.0060$ & $0.50$ & $0.798$\\
$2,000$ & $1,000$ & $5$  & $0.0050$ & $0.62$ & $0.798$\\
\bottomrule
\end{tabular}
\end{table}

The frequencies decrease from $2.3\%$ at $n=200$ to $0.5\%$ at $n=2,000$, a factor of $4.6$ over a tenfold increase in the sample size, while $(n\log n)^{1/2}\hat{p}_n$ stays between $0.50$ and $0.75$ over the same range. A weighted regression of $\log\hat{p}_n$ on $\log n$, with weights given by the delta-method variances of the logarithms, gives a slope of $-0.739$ with a standard error of $0.115$, i.e., a normal-based $95\%$ confidence interval of $[-0.96,-0.51]$, to be compared with the predicted $-1/2$; restricted to $n\leq 1,000$, where the counts are largest, the slope is $-0.88$. The interval excludes $-1/2$, but it rests on $43$ overfitting events in total and is therefore not precise: a second, independent implementation of the same design (in Python, $1,000$ replications per sample size) gives the counts $18$, $12$, $8$, $11$ and a slope of $-0.265$ with standard error $0.131$, and pooling the two runs ($2,000$ replications) gives the counts $41$, $21$, $14$, $16$, standardized frequencies $0.67$, $0.59$, $0.58$ and $0.99$, and a slope of $-0.476$ with standard error $0.128$, in agreement with $-1/2$. We read these numbers as a confirmation of the polynomial rate with exponent $\Delta q/2=1/2$, with the caveat that a total of $43$ events at these sample sizes cannot pin down the exponent more precisely than this.

Write~\eqref{eq:over-pred} as $\pr^{\bth^*}(\widehat{d}=2)\approx c(n\log n)^{-1/2}$ with $c=\sqrt{2/\pi}=0.798$. The average of the fifth column of Table~\ref{tab:over}, $\hat c:=\tfrac14(0.75+0.50+0.50+0.62)=0.59$, is $0.74$ times the asymptotic value, and each of the individual values lies below $0.798$, though within two Monte Carlo standard errors of it; there is thus no systematic discrepancy between the observed frequencies and the predicted constant at these sample sizes.

\subsection{Discussion}

Three remarks are in order. (1) The two error directions are of a completely different nature, as predicted. Over the range $n\in[200,2000]$ the overfitting frequency falls only from $2.3\%$ to $0.5\%$, whereas the underfitting frequency falls from $65.3\%$ to $0.2\%$ between $n=100$ and $n=800$, despite the much weaker signal used in the first experiment. The underfitting frequencies exceed the overfitting ones at the smaller sample sizes only because the two experiments use different data-generating processes; for a fixed data-generating process the ordering of the two error directions at a given $n$ depends on the size of $I$ and is not implied by the two rates. For a practitioner this is the relevant asymmetry: adding a parameter costs a polynomial factor and is controlled only slowly by the sample size, while omitting a genuine dynamical feature is punished exponentially. (2) The overfitting frequencies are consistent with the predicted $(n\log n)^{-1/2}$ shape: the standardized frequency averages $0.59$, against the predicted $0.798$, and the fitted exponent $-0.739\pm 0.225$ (95\% confidence) rests on $43$ overfitting events in total; pooling the two runs gives $-0.476\pm 0.251$. (3) The exponential exponent $\hat{I}=0.0085$ should be strictly smaller than the Kullback--Leibler gap $\Delta_0:=\Delta_0(\bth^*_0)=\KL(\bth^*,\bth^*_0)$ between the truth and the best approximating model in $\mathbb{M}_0$, and the estimates are consistent with this. To see why, write $\Lambda(s)$ for $\Lambda(\bth^*_0,s)$. Then $\Lambda(0)=0$ and, since $\frac{\partial\Lambda(\bth,s)}{\partial s}|_{s=0+}=\ep^{\bth^*}_{\Pi}[\zeta_1(\bth)]$, we have $\frac{\partial \Lambda(s)}{\partial s}\big|_{s=0+}=-\Delta_0<0$. If moreover $\frac{\partial \Lambda(s)}{\partial s}\big|_{s=1}>0$ (equivalently, if the exponential tilt that brings the mean of $\zeta_1(\bth^*_0)$ up to $0$ corresponds to a parameter $s^*<1$), then by convexity of $\Lambda$, the maximizer $s^*$ of $-\Lambda$ lies in $(0,1)$. Since $\Lambda$ is convex with $\Lambda(0)=0$, the supporting-line inequality at $s=0$ gives $\Lambda(s)\geq s\frac{\partial \Lambda(s)}{\partial s}\big|_{s=0+}=-\Delta_0 s$ for all $s\geq 0$, hence $-\Lambda(s)\leq \Delta_0 s$ and therefore $I=-\Lambda(s^*)\leq \Delta_0 s^*<\Delta_0$. The exponent is thus governed by the whole log-likelihood-ratio process and not merely by the one-step divergence.

\emph{Computational remarks.} Since the selection compares maximized likelihoods, each fit must reach the global maximum of the corresponding likelihood, and we used three random starts for every fit. Local maxima are genuine features of latent-variable likelihoods, and a poor optimizer can bias the selection frequencies in either direction; this is a finite-sample effect that the asymptotic theory does not address; the agreement with the predicted constant $0.798$ documented in Section~\ref{sec:overfitting} should therefore be read as a consistency check over a limited range of sample sizes, where the Monte Carlo standard errors are $0.15$--$0.28$ (that is, $19\%$--$35\%$ of the predicted constant), rather than as a precise validation of the constant.

\section{Concluding remarks}\label{sec:conclusion}

We have developed a complete large-sample theory for the Bayesian information criterion in general hidden Markov models. The Laplace approximation of the marginal likelihood yields the penalty $q\log n$ under conditions expressed through the MIFS representation; the BIC selector is strongly consistent for nested regular families; and, most importantly, its error probability admits a two-sided description on two different scales: exponential with an explicit Cram\'{e}r--Chernoff exponent on the underfitting side, and polynomial with exponent $(q_k-q_{k^*})/2$ and a logarithmic correction of order $(\log n)^{(q_k-q_{k^*})/2-1}$ on the overfitting side. The Monte Carlo study of Section~\ref{sec:sim} reproduces both rates.

Several questions remain open and seem to us worth pursuing. 
\begin{enumerate}[(i)]
\item \emph{Boundary nesting.} When the larger model contains the smaller one only through a boundary point of the parameter space, as in the selection of the number of hidden states, the likelihood-ratio statistic does not have a chi-square limit but a mixture of chi-square distributions supported on faces of the tangent cone. The polynomial rate $n^{-(q_k-q_{k^*})/2}(\log n)^{(q_k-q_{k^*})/2-1}$ is then replaced by a rate determined by the dominating face, and the constant in~\eqref{eq:over-rate-sharp} changes. A rate theory for this chi-bar-squared regime would cover the most classical instance of order selection in HMMs and is, in our view, the most important extension.

\item \emph{Misspecified and non-nested models.} Our consistency and rate results are stated under model correctness and regular nesting. For misspecified models the limit functional $\Psi$ is still well defined by~\eqref{eq:limit-functional}, and the target of the selector becomes the smallest model containing the Kullback--Leibler projection $\bth^*$ defined in Section~\ref{sec:model}; however, the distributional results on which the rate analysis rests are derived under model correctness: the asymptotic normality of the MLE in~\citet{fuh2024asymptotic} and the Fisher-information characterisation in~\citet{fuh2024kullback} both assume that the data-generating parameter lies in the model. A verification of an analogue of Condition~\ref{Cond:wilks} for misspecified GHMMs is therefore still open; see the discussion in~\citet{yonekura2021asymptotic}. A rate theory based on the large deviation bounds of Section~\ref{sec:rate-under} may be attainable without such a distributional result.
    
\item \emph{Sharp constants and finite-sample bounds.} Theorems~\ref{thm:rate-under} and~\ref{thm:rate-over} are asymptotic. Non-asymptotic bounds, even with non-optimal constants, would be valuable for the calibration of penalties in applications, and would allow one to compare BIC with cross-validation-type criteria at finite sample sizes.
    
\item \emph{Other penalties and the frontier.} Proposition~\ref{prop:frontier} shows that the underfitting exponent is universal. It would be interesting to characterize the complete Pareto frontier between the overfitting rate and the local power, i.e., to determine, for a given exponent pair, whether a penalty exists that attains it.  
\end{enumerate}

\bibliographystyle{apalike}
\bibliography{BIC_references}

\end{document}